\documentclass[11pt]{article}
\usepackage[a4paper, margin=1in]{geometry}
\usepackage{amsfonts,latexsym,hyperref,ulem, color}
\usepackage{amssymb,graphics,graphicx}
\usepackage{amsfonts,latexsym}
\usepackage{bbm}
\usepackage{amscd}
\usepackage{amssymb}
\usepackage{amsthm}
\usepackage[utf8]{inputenc} 
\usepackage[T1]{fontenc}
\usepackage{amsmath}
\usepackage{amsfonts}
\usepackage{amssymb}
\usepackage{graphicx} 
\usepackage{enumerate}

\newtheorem{thm}{Theorem}[section] %
\newtheorem{prop}[thm]{Proposition} %
\newtheorem{cor}[thm]{Corollary} %
\newtheorem{lemma}[thm]{Lemma} %
\newtheorem{defn}{Definition}[section] %
\newtheorem{rem}[thm]{Remark} %

\newcommand\R{\mathbb{R}}
\newcommand\N{\mathbb{N}}
\newcommand\Z{\mathbb{Z}}

\newcommand\T{\mathbb{T}}
\newcommand\supp{\operatorname{supp}}

\newcommand{\ito}{{It\^o }}
\providecommand{\keywords}[1]{\textbf{\noindent\textit{Keywords---}} #1}
\providecommand{\msc}[1]{\textbf{\noindent\textit{MSC 2020 codes---}} #1}
\newcommand{\pbesov}[1]{p_{\mathrm{Besov},#1}}

\title{Generalized $p$-th variation and wavelets}
\author{
	\textsc{Purba Das}
	\thanks{Department of Mathematics, King's College London, UK (E-mail: \it{purba.das@kcl.ac.uk})}
	\and
	\textsc{C\'eline Esser} 
	\thanks{Université de Liège, Allée de la Découverte 12, B-4000 Liège, Belgium (E-mail: {\it celine.esser@uliege.be})}
}
\date{}

\allowdisplaybreaks
\begin{document}
\maketitle
\begin{abstract}
We study the generalized $p$-th variation of a continuous path along a given sequence of partitions and its interplay with wavelet coefficients. Existing characterisations of generalized $p$-th variation are expressed in terms of a Schauder basis built from the partition sequence itself. We replace these partition-dependent coordinates with path coefficients in a fixed wavelet basis, which provides a common multiscale description of the path and allows comparison across different partition sequences. 
\par We give sufficient conditions, formulated as weighted $\ell^p$-norms of the wavelet coefficients, for a path to have bounded generalized $p$-th variation along a balanced partition sequence, and we show that these conditions depend on the partition only through its mesh. Conversely, along balanced complete refining sequences, the generalized $p$-th variation controls the same $\ell^p$-norms of the wavelet coefficients. Together with classical embeddings, these estimates place the generalized $p$-th variation space between two Besov spaces at the critical smoothness, with the space of paths of finite classical $p$-variation lying in between.
We conclude the paper by showing that for paths with positive H\"older regularity, the critical exponents measuring roughness through Besov regularity, through classical variation, and through variation along a partition sequence all coincide; in particular, this exponent does not depend on the choice of partition sequence. Finally we provide a higher-order pathwise \ito formula independent of the choice of partition sequence. 
\end{abstract}
\smallskip
    
\noindent\keywords{ generalized $p$-th variation; variation index; wavelet coefficients; Besov spaces; refining sequences; fractional Brownian motion.}
\\ \msc{26A16, 26A45, 42C40, 46E35, 60G17, 60G22}
\tableofcontents 

\section{Introduction}
The quadratic variation along a sequence of partitions was originally introduced by \cite{follmer1981} to prove a pathwise It\^o formula.  \cite{perkowski2019} introduced the notion of $p$-th variation along a partition $\pi$ as a natural generalization of quadratic variation. As expected, the $p$-th variation appears in the rough pathwise  It\^o formula as well as a pathwise It\^o isometry-type formula for paths/process that are rougher than semimartingales. Explicit examples of paths with a given $p$-th variation along the dyadic partition sequence were constructed in \cite{Misura2019}, where the Faber-Schauder basis was used for the construction of such paths.
\par Even though the $p$-th variation is a natural object arising in the rough It\^o formula, as shown by  \cite{schied2016}, the class of paths with finite quadratic variation along a given sequence of partitions is not even a vector space.  In a recent work \cite{das2025}, a class of continuous paths with generalized $p$-th variation along a prescribed partition sequence $\pi$ was introduced, denoted by $\mathcal{X}_\pi^p$. This generalized class $\mathcal{X}_\pi^p$ not only has a vector space structure, but is a Banach space when equipped  with a suitable norm. In the same paper, under appropriate assumptions on the partition sequence $\pi$, the elements of $\mathcal{X}_\pi^p$  are characterized in terms of the coefficients of the Schauder basis associated with $\pi$. This partition-dependent Schauder basis was introduced in \cite{das2021}, to provide sufficient conditions under which quadratic variation is invariant across suitably regular partition sequences. While this description is particularly well adapted to a fixed partition sequence, the corresponding Schauder basis, and hence the associated coefficients, depend strongly on the choice of $\pi$.

This dependence on the partition sequence makes it difficult to compare generalized $p$-th variation of a given path along different partition sequences.

The purpose of this work is to replace these partition-dependent coordinates by coefficients with respect to a fixed wavelet basis. Since the wavelet system is chosen independently of the partition sequence, this provides a common multiscale description of the path which can be used to study and compare its $p$-th variation along different sequences of partitions. 
Such a partition-independent description is particularly relevant because the dependence of quadratic variation (and hence $p$-th variation) on the choice of the partition sequence can be extreme. Freedman~\cite[pp.~47--48]{freedman} (originally proved by Besicovitch and Schoenberg \cite[Theorem 3]{Besicovitch1961}) showed in his book that for any continuous function $x$ one can find a sequence of partitions along which the quadratic variation vanishes. More generally, Davis, Ob{\l}\'oj, and Siorpaes~\cite[Theorem~7.1]{davis2018} showed that, for a continuous path whose quadratic variation can be made arbitrarily large on every subinterval, any prescribed increasing function $A$ with $A(0)=0$ can be obtained as the limit of quadratic variations along a suitable refining sequence of partitions. Their Theorem~7.4 establishes the corresponding result for Brownian motion with random partitions. Related results for generalized $p$-th variation appear in \cite{das2025}. 
This strong dependence on the partition sequence motivates the search for a common system of coordinates that does not itself depend on the partition. Wavelet coefficients provide precisely such a framework.

Besov spaces provide a natural functional framework for describing the global regularity of continuous paths; see, for instance, \cite{Meyer1993book,Triebel1983}. One of their main advantages in the present context is that this regularity can be characterized through multiscale coefficients. In particular, classical results of  \cite{Ciesielski1993} characterize Besov spaces in terms of the coefficients of the Faber--Schauder expansion, or equivalently through second-order dyadic increments. Besov spaces also admit well-known characterizations in terms of wavelet coefficients (see \cite{Meyer1993book}), making them particularly well suited to the partition-independent multiscale approach developed here.

A further connection between Besov regularity and dyadic $p$-th variation was established by \cite{rosenbaum2009}, who obtained a characterization of Besov spaces using dyadic $p$-th variations. More precisely, for $1/p<s<1$, the Besov space $B^s_{p,q}([0,1])$ can be characterized by suitable weighted norms of these discrete variations. Our approach builds on this connection by introducing wavelet criteria for generalized $p$-th variation along more general partition sequences, using coefficients that are independent of the partition. In particular, when the associated sequence of scales has uniformly bounded gaps, the boundedness of our wavelet criterion is equivalent to membership in a classical Besov space.

{
Our first main result gives sufficient conditions for bounded generalized $p$-th variation along balanced partition sequences in terms of weighted $\ell^p$-norms of wavelet coefficients. These criteria involve the mesh of the partition but not the positions of its points. A fractional Brownian motion example shows that the sufficient condition cannot, in general, be reversed for every choice of the truncation parameter below the critical endpoint. At the critical scale, however, we establish a converse estimate for balanced and complete refining partition sequences. Together with classical embeddings, this gives
\[
B^{1/p}_{p,1}([0,1])\subset \mathcal V_{p\text{-var}}\subset \mathcal X^p_\pi\subset B^{1/p}_{p,\infty}([0,1]).
\]
The Besov bounds are expressed through coefficients in a fixed wavelet basis, independently of the partition sequence.

Our second main result concerns the critical exponents associated with these different notions of regularity. For paths with positive H\"older regularity and balanced refining partition sequences with vanishing mesh and bounded gap, we obtain
\[
p^\pi(x)=p_{\mathrm{var}}(x)=p_{\mathrm{Besov},q}(x),\qquad 1\le q\le\infty.
\]
Thus, although generalized $p$-th variation may depend on the choice of partition sequence, its critical index does not within this class. The equality between the two variation indices was already established in \cite{kim2026}, while the invariance of $p$-th variation itself across partition sequences was studied in \cite{cont2026proughness}}. Our contribution is to identify the common value of the variation indices with the critical Besov indices through wavelet coefficients that are independent of the partition sequence.

\medskip
\noindent\textit{Preview:} The paper is organized as follows. Section~\ref{sec: defn} recalls the partition sequences, variation spaces, and wavelet framework. Section~\ref{sec: wavelet} establishes the wavelet criteria, their Besov interpretation, and the fractional Brownian motion counterexample. Section~\ref{sec: reversed} proves the converse estimate at the critical scale. Section~\ref{sec: invariance} studies the corresponding variation and Besov indices. Section~\ref{sec: ito} provides a pathwise change of variable formula at every order above the critical one, valid and invariant along every sequence of partitions. The longer proofs are collected in Section~\ref{sec: proof}.

\medskip \noindent \textit{AI Discloser.} The authors used Claude (Anthropic)  and ChatGPT (OpenAI) to assist with reviewing proofs, identifying possible gaps in mathematical arguments. The authors evaluated the suggestions and take full responsibility for the results, proofs, and final text of the paper.

\section{Definition and preliminaries}\label{sec: defn}

We collect the notation and preliminary results used throughout
the paper.

\subsection{Sequences of partitions}

For a fixed $T>0$, we shall consider a (deterministic) sequence of partitions $\pi=(\pi^n)_{n \ge 0}$ of $[0,T]$
    \begin{equation*}
    	\pi^n = \left(0=t^n_0<t^n_1<t^n_2<\cdots<t^n_{N(\pi^n)}=T\right),
    \end{equation*}
    where we denote $N(\pi^n)$ the number of intervals in the partition $\pi^n$. By convention, $\pi^0 = \{0, T\}$. For example, the dyadic partition sequence, denoted by $\mathbb{T} \equiv \pi$, contains partition points $t^n_k = kT/2^n$ for $n \in \mathbb{N}$, $k = 0, \cdots, 2^n$.
    
    \begin{defn} [Refining sequence of partitions]	\label{Def : refining partition}
    	A sequence of partitions $\pi=(\pi^n)_{n \ge 0}$ is said to be \textit{refining (or nested)}, if $t\in \pi^m$ implies $t\in \cap_{n\geq m} \pi^n$ for every $m \in \mathbb{N}$. In particular, we have $\pi^1\subseteq \pi^2 \subseteq \cdots$. 
    \end{defn}
    
    For a partition sequence $\pi=(\pi^n)_{n \ge 0}$, we write
    \begin{equation}	\label{def : mesh size}
    	\underline{\pi^n} := \inf_{i = 0, \cdots, N(\pi^n)-1} \vert t^n_{i+1} - t^n_i \vert, \qquad \qquad
    	|\pi^n| := \sup_{i = 0, \cdots, N(\pi^n)-1} \vert t^n_{i+1} - t^n_i \vert,
    \end{equation}
    the size of the smallest and the largest interval of $\pi^n$, respectively. In the following, we denote $\Pi([0, T])$ the collection of all refining partition sequences $\pi$ of $[0, T]$ with vanishing mesh, i.e., $|\pi^n| \rightarrow 0$ as $n \rightarrow \infty$.

 \begin{defn} [Finitely refining sequence of partitions]    \label{def.finite.refining}
    	A sequence of partitions $\pi=(\pi^n)_{n \ge 0}$ in $\Pi([0, T])$ is said to be \textit{finitely refining}, if there exists a positive integer $M$ such that the number of partition points of $\pi^{n+1}$ within any two consecutive partition points of $\pi^n$ is always bounded above by $M$, irrespective of $n \ge 0$.
    \end{defn}

\begin{defn} [Balanced sequence of partitions] \label{def.balance}
A sequence of partitions $\pi=(\pi^n)_{n \ge 0}$ is said to be \textit{balanced}, if there exists a constant $c>1$ such that 
\begin{equation}    \label{eq.balance}
    \frac {|\pi^n|}{\underline{\pi^n}}\leq c
\end{equation}
holds for every $n \in \mathbb{N}$.
\end{defn}

While the finitely refining property controls the number of subintervals created at each refinement step, the balanced property ensures that all intervals of a given partition have comparable lengths.

\begin{defn} [Sequence of partitions with uniformly bounded gap]
A sequence of partitions $\pi=(\pi^n)_{n \ge 0}$ is said to have \textit{bounded gap}, if there exists a constant $K<\infty$ such that 
\begin{equation}    \label{eq.bounded gap}
\frac {|\pi^n|}{|\pi^{n+1}|}\leq K
\end{equation}
holds for every $n \in \mathbb{N}$.
\end{defn}
    
    \begin{defn} [Complete refining sequence of partitions]   \label{def.complete refining}
    	A finitely refining sequence of partitions $\pi=(\pi^n)_{n \ge 0}$ is said to be \textit{complete refining}, if there exist positive constants $a$ and $b$ such that
    	\begin{equation}    \label{def: complete refining}
    		1+a \leq \frac{|\pi^n|}{|\pi^{n+1}|} \leq b,
    	\end{equation}
    	holds for every $n \in \mathbb{N}$.
    \end{defn}

These assumptions will play different roles in the sequel. The balanced property is sufficient for our upper estimates of generalized $p$-th variation, while the converse estimates require complete refinement. The bounded gap condition will also allow us to compare the wavelet criteria associated with different partition sequences.

\subsection{p-th variation}

Let $C^0([0,T])$ denote the space of real-valued
continuous functions on $[0,T]$.

\begin{defn}  \label{Def: p-th variation}
Let $p > 0$. A continuous path $x \in C([0, T])$ is said to have a $p$-th variation along a sequence of partitions $\pi = (\pi^n)_{n\geq 0 }$ with vanishing mesh if the sequence of measures
\begin{align}\label{def: discrete p-th variation}
    \mu_n := \sum_{[t^n_{\ell} ,t^n_{\ell+1}]\in\pi^n} \delta(\cdot  - t^n_{\ell} )|x(t^n_{\ell+1}) - x(t^n_{\ell})|^p
\end{align}
converges weakly to a measure $\mu$ without atoms. In that case we write $x \in V^p_\pi$ and $[x]^{(p)}_\pi (t):= \mu([0, t])$ for $t \in [0, T]$, and we call $[x]^{(p)}_\pi$ the $p$-th variation of $x$.

\end{defn}

The following lemma provides a simple characterization of $p$-th variation in terms of discrete sums, see \cite[Lemma 1.3]{perkowski2019}.

\begin{lemma}
Let $p>0$, let $\pi=(\pi^n)_{n\geq 0}$ be a sequence of partitions of $[0,T]$ with vanishing mesh, and let $x\in C^0([0,T])$. Then $x \in V^p_\pi$ if and only if there exists a continuous function $[x]^{(p)}_\pi$ such that, for every $t \in [0, T]$,
\begin{equation*}    {[x]_{\pi^n}^{(p)}(t) := \sum_{\ell=0}^{N(\pi^n)-1}\mathbf{1}_{\{t^n_{\ell+1}\le t\}}\big|x(t^n_{\ell+1})-x(t^n_\ell)\big|^p} \xrightarrow[]{n \to \infty} [x]_{\pi}^{(p)}(t)\qquad \forall\,t\in[0,T], \end{equation*}
If this property holds, then the convergence is uniform in $t$.
\end{lemma}

Note that functions in $V^p_\pi$ do not necessarily have finite $p$-variation in the usual sense. Recall that the $p$-variation of a function $x \in C([0,T], \R)$ is defined as 
\[\|x\|_{p-var} := \left(\sup_{P\in \mathcal P([0,T])} \sum_{ [t_j,t_{j+1}]\in P} \big \vert x(t_{j + 1}) - x(t_j)\big\vert^p\right)^\frac1p,\]
where $\mathcal P([0,T])$ denotes the set of all finite partitions of $[0,T]$, see e.g. \cite{DudleyBook}. The class of all functions with finite $p$-variation is denoted as $\mathcal V_{p-var}$. 

A classical example illustrating the distinction between
these two notions is Brownian motion $B$.   For any fixed
deterministic refining partition sequence $\pi$ with vanishing
mesh, one has $[B]_\pi^{(2)}(t)= t$ almost surely for all $t \in [0, T]$. Nevertheless, Brownian sample paths have
infinite classical $2$-variation almost surely, that is, $\mathbb P (\|B\|_{2-var} = \infty)=1$. 

\par As shown by \cite{schied2016}, the class $V^p_\pi$ is not a vector space even for $p=2$. To overcome this limitation, in \cite{das2025}, a generalised $p$-th variation space was introduced, which turned out to be a Banach space.

\begin{defn}\label{Def : p norm and Xp space}
For $x \in C^0([0, T])$, $p \ge 1$, and $\pi \in \Pi([0, T])$, we denote
\begin{equation*}
\Vert x \Vert^{(p)}_{\pi} := |x(0)| + \sup_{n \in \N} \, \Big([x]_{\pi^n}^{(p)} (T)\Big)^{\frac{1}{p}}
\end{equation*}
and consider the subspace of $C^0([0, T])$:
\begin{equation}    \label{def : x p pi space}
\mathcal X^{p}_{\pi} := \{x \in C^0([0, T])\, :  \Vert x \Vert^{(p)}_{\pi} < \infty\}.
\end{equation}
We say $\mathcal X^{p}_{\pi}$ is the class of continuous functions with finite \textit{(generalized) $p$-th variation} along $\pi$.
\end{defn}
As discussed in \cite{das2025},  one has
\[\Vert x \Vert^{(p)}_{\pi} <\infty \;\iff \; \limsup_n [x]^{(p)}_{\pi^n} < \infty.\]

\subsection{Wavelet basis}
For simplicity, we restrict ourselves to the interval $[0,1]$ throughout this section, without loss of generality. For $x\in C^0([0,1])$, we first introduce a modification that allows us to extend the function by zero extension to $\mathbb R$ while preserving its continuity, (global) H\"older regularity and $p$-th variation. To this end we (uniquely) decompose  
\[
x(t)=\tilde{x}(t)+y(t),
\]
where,
\[
\tilde{x}(t)=x(0)+(x(1)-x(0))t
\quad \text{and} \quad y(t)=x(t)-\tilde{x}(t).
\]
Clearly, $y(0)=y(1)=0$ and $y\in C^\alpha([0,1])$ if and only if $x\in C^\alpha([0,1])$, for $0<\alpha<1$.

The affine part does not contribute to the asymptotic $p$-th variation along any choice of partition with vanishing mesh. Indeed, for every partition
$\pi^n=\{0=t_0^n<t_1^n<\cdots<t_{N(\pi^n)}^n=1\}$, we have
\begin{align*}
[\tilde x]_{\pi^n}^{(p)}(1)
&= \sum_{\ell=0}^{N(\pi^n)-1}\left|\tilde{x}(t_{\ell+1}^n)-\tilde{x}(t_\ell^n)\right|^p\\
&= |x(1)-x(0)|^p\sum_{\ell=0}^{N(\pi^n)-1}|t_{\ell+1}^n-t_\ell^n|^p
\leq|x(1)-x(0)|^p|\pi^n|^{p-1}\xrightarrow[n\to\infty]{}0,
\end{align*}
as a consequence of $p>1$ and $|\pi^n|\to0$. Moreover, by the triangle inequality,
\[
\left|\bigl([x]_{\pi^n}^{(p)}(t)\bigr)^{1/p}-\bigl([y]_{\pi^n}^{(p)}(t)\bigr)^{1/p}\right|
\leq\bigl([\tilde{x}]_{\pi^n}^{(p)}(1)\bigr)^{1/p}\longrightarrow0,
\]
uniformly for $t\in[0,1]$. Consequently, the boundedness of the discrete (generalized) $p$-th variations along
$\pi=(\pi^n)_n$ is unchanged if $x$ is replaced by $y$. In particular,
\[
x\in\mathcal X_\pi^p \quad\Longleftrightarrow\quad y\in\mathcal X_\pi^p.
\]
The same holds for $V_\pi^p$, and their limiting $p$-th variations i.e.  whenever they exist they coincide.

We may therefore restrict ourselves to functions vanishing at the endpoints when studying asymptotic $p$-th variation. We extend $y$ by zero outside $[0,1]$. Since $y(0)=y(1)=0$, this extension, still denoted
by $y\in C_c^0(\mathbb R)$. Moreover, if $x\in C^\alpha([0,1])$ for some $0<\alpha<1$, then $y\in C_c^\alpha(\mathbb R)$.

We consider a compactly supported orthonormal wavelet basis associated with a multiresolution analysis.
Let $\psi$ and $\varphi$ denote the mother wavelet and the corresponding scaling function, respectively.
Throughout the manuscript we assume that both belong to $C^1(\mathbb R)$ and that $\psi$ has at least one vanishing moment.
Up to an integer translation, we assume that
\[
\operatorname{supp}\psi\subset[0,R]
\]
for some $R>0$. We use the $L^\infty$-normalization
\[
\psi_{j,k}(t)=\psi(2^jt-k)
\]
and define the corresponding wavelet coefficients by
\[
c_{j,k}:=2^j\int_{\mathbb R}y(t)\psi(2^jt-k)\,dt=2^j\int_0^1\bigl(x(t)-\tilde{x}(t)\bigr)\psi(2^jt-k)\,dt.
\]
Since $\int_{\mathbb R}\psi(t)\,dt=0$, we obtain
\begin{equation}\label{eq: bound c_jk}
|c_{j,k}|
\leq \int_{\mathbb R}\left|y(2^{-j}(u+k))-y(2^{-j}k)\right||\psi(u)|\,du 
\leq \|\psi\|_{L^1}\omega_y(R2^{-j}),
\end{equation}
where $\omega_y$ denotes the modulus of continuity of $y$. In particular, if $x\in C^\alpha([0,1])$
for some $0<\alpha<1$, then
\[
|c_{j,k}|\lesssim 2^{-\alpha j},
\]
where the implicit constant depends on $x$, $\psi$ and $\alpha$.

With the normalization introduced above, the wavelet decomposition of $y$ is given by
\[
y(t) =g(t)+\sum_{j\geq0}\sum_{k\in\mathbb Z}c_{j,k}\psi(2^jt-k),
\]
where
\[
g(t)=\sum_{k\in\mathbb Z}C_k\varphi(t-k),\qquad C_k=\int_{\mathbb R}y(t)\varphi(t-k)\,dt,
\]
is the low-frequency part. Since $y$ and $\varphi$ are compactly supported, only finitely many
coefficients $C_k$ are nonzero. In particular, $g\in C^1(\mathbb R)$.

Consequently, for every $t\in[0,1]$,
\begin{equation}\label{eq: wavelet expansion}
x(t) =\tilde{x}(t)+g(t)+\sum_{j\geq0}\sum_{k\in\mathbb Z}
c_{j,k}\psi(2^jt-k).
\end{equation}

The low-frequency part $g$ does not contribute to the asymptotic $p$-th variation for any $p>1$ and any partition sequence $\pi$ with vanishing mesh. Indeed,
\[
[g]_{\pi^n}^{(p)}(1)
\leq
\|g'\|_\infty^p
\sum_{\ell=0}^{N(\pi^n)-1}
|t_{\ell+1}^n-t_\ell^n|^p
\leq
\|g'\|_\infty^p|\pi^n|^{p-1}
\xrightarrow[n\to\infty]{}0.
\]

Hence, by the triangle inequality, the asymptotic $p$-th variation of $y$ is unchanged if we subtract $g$.
Together with the preceding argument for the affine part, this shows that we may restrict ourselves to
the wavelet component
\[
 \sum_{j\geq0}\sum_{k\in\mathbb Z} c_{j,k}\psi(2^jt-k)
\]
when studying generalized $p$-th variation.

Finally, we introduce the following (partition independent) object, which will be used throughout the paper:
\begin{align}\label{Eq: A_j}
A_j^{(p)}
:= \Big(\sum_{k\in\mathbb Z}|c_{j,k}|^p\Big)^{1/p}, \qquad j=0,1,\ldots.
\end{align}
Since $y$ and $\psi$ are compactly supported, only finitely many coefficients $c_{j,k}$ are nonzero
at each scale. In particular, $A_j^{(p)}$ is well-defined. Note also that $A_j^{(p)}$ depends only on $x$ and the
chosen wavelet basis, and not on the partition sequence $\pi$.

\section{\texorpdfstring{$p$}{p}-th variation and wavelet coefficients}\label{sec: wavelet}
The results obtained in \cite{das2025}, in particular \cite[Proposition 4.2 and Theorem 4.3]{das2025} provide conditions on the Schauder coefficients which characterize the
boundedness of the (generalized) $p$-th variations along a given partition sequence $\pi$. 

However, the Schauder basis used in \cite{das2025} is constructed from the partition sequence $\pi$ itself.  Consequently, both the basis and the associated coefficients depend strongly on the choice of $\pi$. This makes it difficult to compare the behaviour of the $p$-th variation of a given path along different partition sequences. To overcome this difficulty, we now establish sufficient conditions for the boundedness of generalized $p$-th variation in terms of wavelet coefficients. Since the wavelet basis is fixed independently
of the partition sequence, these coefficients provide a common multiscale representation of the path.

\subsection{Wavelet criteria}

In this section, we  prove an upper bound of generalized $p$-th variation along any balanced sequence of partitions $\pi$ with a weighted $L^p$ norm of wavelet coefficients. We would like to remark that in the following theorem, only the maximum step size of the partition, i.e. $|\pi^n|$ plays a role in the upper bound, and this can be replaced by the step size of dyadic partition at an appropriate level. This suggests generalized $p$-th variation along any balanced sequence of partitions with mesh going to zero at a similar speed can be upper bounded by a single weighted $L^p$ norm of wavelet coefficients (see Remark \ref{Remark: eta-pi iff eta-sigma} for details).

\begin{thm}\label{thm: eta to wavelet}
Let $p>1$ and let $\pi=(\pi^n)_{n\geq 0}$ be a balanced sequence of partitions of $[0,1]$ with vanishing mesh. Let  $x\in C^\alpha([0,1])$ for some $0<\alpha<1$.  Let $\psi$ be a compactly supported wavelet of class $C^1$, with at least one vanishing moment. Fix
\[
0<\beta<\min\{1,p\alpha\},
\]
and define
\begin{align}\label{def: J_beta}
 J^\pi_\beta(n):= \left\lfloor \frac1\beta \log_2\left(\frac{1}{|\pi^n|}\right)\right\rfloor\in\mathbb N.
\end{align}
Recall $A^{(p)}_j$ is defined in \eqref{Eq: A_j}. If one sets
\begin{align}\label{eq: eta}
\eta_{n,\beta}^{\pi,(p)} := |\pi^n|^{p-1} \left( \sum_{j=0}^{J^\pi_\beta(n)} 2^{j(1-\frac1p)} A^{(p)}_j \right)^p    
\end{align}
then
\[
\limsup_{n\to\infty}\, [x]_{\pi^n}^{(p)}(1)
\lesssim \limsup_{n\to\infty}\eta_{n,\beta}^{\pi,(p)}.
\]
In particular,
\[
\limsup_{n\to\infty}\eta_{n,\beta}^{\pi,(p)}<\infty
\quad\Longrightarrow\quad  x\in\mathcal{X}_\pi^p.
\]
\end{thm}

\begin{rem}
By the definition of $J^\pi_\beta(n)$ in \eqref{def: J_beta}, we have
\[
2^{-\beta(J^\pi_\beta(n)+1)}
<|\pi^n|
\leq 2^{-\beta J^\pi_\beta(n)}.
\]
Consequently, equation \eqref{eq: eta} can be rewritten as 
$$ \eta_{n,\beta}^{\pi,(p)}
\asymp  
\left(
\sum_{j=0}^{J^\pi_\beta(n)}
2^{(j-\beta J^\pi_\beta(n))(1-\frac1p)} A^{(p)}_j \right)^p.$$
Note that $\eta_{n,\beta}^{\pi,(p)}$ depends on the partition $\pi^n$ only through its mesh size $|\pi^n|$,
and not through the positions or values of its partition points.
\end{rem}

\begin{rem}
Assume in addition that
\[
x\in \bigcap_{0<\varepsilon<1/p}
C^{1/p-\varepsilon}([0,1]).
\]
Then the conclusion of Theorem~\ref{thm: eta to wavelet}
holds for every $\beta\in(0,1)$.  For every fixed $n$, the quantity $\eta_{n,\beta}^{\pi,(p)}$ is
non-increasing with respect to $\beta$. Moreover, the implicit constant in
the estimate
\[
\limsup_{n\to\infty}[x]_{\pi^n}^{(p)}
\lesssim
\limsup_{n\to\infty}\eta_{n,\beta}^{\pi,(p)}
\]
is independent of $\beta$. Therefore,
\[
\limsup_{n\to\infty}[x]_{\pi^n}^{(p)}
\lesssim
\inf_{0<\beta<1}
\limsup_{n\to\infty}\eta_{n,\beta}^{\pi,(p)}
=
\lim_{\beta\uparrow1}
\limsup_{n\to\infty}\eta_{n,\beta}^{\pi,(p)}.
\]
\end{rem}

Since the wavelet coefficients are independent of the partition sequence, it is natural to compare the corresponding criteria for different partition sequences. The following proposition shows that their boundedness is preserved whenever the associated sequences of scales remain sufficiently close.

\begin{prop}\label{prop:partitioncomparable}
Fix $p>1$, $\beta\in(0,1]$ and $x\in C^0([0,1])$,  and let $\pi=(\pi^n)_{n\geq0}$ and $\sigma=(\sigma^n)_{n\geq0}$ be two partition sequences with vanishing mesh. Define
\[
\mathcal J_\beta^\pi := \{J_\beta^\pi(n):n\geq0\},
\qquad
\mathcal J_\beta^\sigma := \{J_\beta^\sigma(m):m\geq0\}.
\]
Assume that there exists $K\geq0$ such that, for every
$J\in\mathcal J_\beta^\pi$, there exists
$J'\in\mathcal J_\beta^\sigma$ satisfying
\[
J\leq J'\leq J+K,
\]
and conversely, with $\pi$ and $\sigma$ interchanged. Then
\[
\sup_n\eta_{n,\beta}^{\pi,(p)}<\infty
\qquad\Longleftrightarrow\qquad
\sup_m\eta_{m,\beta}^{\sigma,(p)}<\infty.
\]
\end{prop}

\begin{proof}
Let us set
\[
F_\beta(J) = 2^{-\beta(1-\frac1p)J} \sum_{j=0}^{J} 2^{j(1-\frac1p)}A^{(p)}_j\, , \quad J \geq 0.
\]
By the definition of $J^\pi_\beta(n)$, one has $|\pi^n|^{p-1}
\asymp
2^{-\beta J_\beta^\pi(n)(p-1)},
$ 
with constants independent of $n$. Therefore,
\[
\left(\eta_{n,\beta}^{\pi,(p)}\right)^{1/p}
\asymp
F_\beta(J_\beta^\pi(n))
\]
and similarly,
\[
\left(\eta_{m,\beta}^{\sigma,(p)}\right)^{1/p}
\asymp
F_\beta(J_\beta^\sigma(m)).
\]
Assume that $M_\sigma:=\sup_{m\geq0}F_\beta\bigl(J_\beta^\sigma(m)\bigr) <\infty$. Let $n\geq0$ and set
$
J:=J_\beta^\pi(n).
$ By assumption, there exists $m\geq0$ such that
\[
J\leq J':=J_\beta^\sigma(m)\leq J+K.
\]
Since all the terms in the sum defining $F_\beta$ are non-negative, we have
\[
\sum_{j=0}^{J}2^{j(1-\frac1p)}A^{(p)}_j
\leq
\sum_{j=0}^{J'}2^{j(1-\frac1p)}A^{(p)}_j.
\]
Moreover,
\[
2^{-\beta(1-\frac1p)J}
=
2^{\beta(1-\frac1p)(J'-J)}
2^{-\beta(1-\frac1p)J'}
\leq
2^{\beta(1-\frac1p)K}
2^{-\beta(1-\frac1p)J'}.
\]
Therefore,
\[
F_\beta(J)
\leq
2^{\beta(1-\frac1p)K}F_\beta(J')
\leq
2^{\beta(1-\frac1p)K}M_\sigma.
\]
Since $n$ was arbitrary, it follows that
\[
\sup_{n\geq0}
F_\beta\bigl(J_\beta^\pi(n)\bigr)
\leq
2^{\beta(1-\frac1p)K}
\sup_{m\geq0}
F_\beta\bigl(J_\beta^\sigma(m)\bigr).
\]
Applying the same argument with $\pi$ and $\sigma$ interchanged gives the conclusion. 
\end{proof}

\begin{rem}\label{Remark: eta-pi iff eta-sigma}
Proposition~\ref{prop:partitioncomparable} shows that the boundedness of
the wavelet criterion only depends on which dyadic scales are reached by
the partition sequence, {provided their scale sets satisfy the two-sided bounded-shift assumption of Proposition~\ref{prop:partitioncomparable}.} In particular, if $\pi$ and $\sigma$ are balanced {and their scale sets satisfy this assumption,} and if $x$ satisfies the assumptions of
Theorem~\ref{thm: eta to wavelet}, then
\[
\sup_n\eta_{n,\beta}^{\pi,(p)}<\infty
\qquad\Longleftrightarrow\qquad
\sup_m\eta_{m,\beta}^{\sigma,(p)}<\infty,
\]
and either of these equivalent conditions implies
\[
x\in\mathcal X_\pi^p\cap\mathcal X_\sigma^p.
\]
In other words, there are partition-independent wavelet conditions that guarantee membership of $\mathcal X^p_\pi$ for all balanced partitions $\pi$ simultaneously. {For instance, the condition
\[
\sup_{J\ge0}2^{-\beta(1-1/p)J}\sum_{j=0}^J2^{j(1-1/p)}A_j^{(p)}<\infty
\]
does not involve any partition sequence and implies boundedness of the corresponding wavelet criterion along every sequence with vanishing mesh.} However, we note that the partition-independent wavelet condition is sufficient, not necessary.
\end{rem}

\subsection{Besov space Vs generalized \texorpdfstring{$p$}{p}-th variation space}

Let us now give a Besov interpretation of the wavelet criterion, starting with the dyadic partition sequence.
Recall that the wavelet coefficients introduced in \eqref{eq: wavelet expansion} are those of the zero extension of $y=x-\tilde{x}$ to $\mathbb R$. Throughout the paper, unless specified explicitly,  Besov spaces appearing in the statements are understood on $[0,1]$. The wavelet characterization below is first applied to the zero extension on $\mathbb R$; the relation between these two domains will be specified at the critical indices. It is well-known that the wavelet coefficients $(C_k)_{k\in\mathbb Z}$ and $(c_{j,k})_{j,k}$ characterize Besov regularity. More precisely, for $1\leq p,q\leq\infty$ and $0<s<1$, we have $y\in B^s_{p,q}(\mathbb R)$ if and only if
\[
\Big(\sum_{k\in\Z}|C_k|^p\Big)^{1/p}<\infty
\qquad\text{and}\qquad
\Big(2^{j(s-\frac1p)}A^{(p)}_j\Big)_{j\ge0}\in\ell^q(\N),
\]
where $A^{(p)}_j$ is defined in \eqref{Eq: A_j}; see \cite[Chapter~6, Section~10, (10.1)--(10.2)]{Meyer1993book}, with the usual modifications when $p=\infty$ or $q=\infty$.

Since $y$ and $\varphi$ are compactly supported, only finitely many coefficients $C_k$ are nonzero,
and the first condition is automatically satisfied. 

In particular, at the critical smoothness $s=\frac1p$,
\begin{equation}\label{eq: besov wavelet}
y\in {B^{1/p}_{p,\infty}(\mathbb R)}\iff\sup_{j\ge0}A^{(p)}_j<\infty,
\qquad
y\in {B^{1/p}_{p,1}(\mathbb R)}\iff\sum_{j\ge0}A^{(p)}_j<\infty.
\end{equation}
Since $\tilde{x}$ is affine, it belongs to $B^s_{p,q}([0,1])$ for every $0<s<1$.
As Besov spaces are vector spaces, we have
\[
x\in B^s_{p,q}([0,1]) \quad\Longleftrightarrow\quad y=x-\tilde{x}\in B^s_{p,q}([0,1]).
\]

{
For $1<p<\infty$ and $1/p\le s<1$, the endpoint condition
$y(0)=y(1)=0$ gives, for continuous $x$,
\[
x\in B^s_{p,\infty}([0,1])
\quad\Longleftrightarrow\quad
 y\in B^s_{p,\infty}(\mathbb R),
\]
where on the right $y$ denotes its zero extension. Indeed, the
intrinsic difference-quotient characterization controls increments
inside $[0,1]$. For increments crossing the endpoints, one uses
$\|y\|_{L^p(0,h)}\lesssim h^s$ and the analogous estimate near $1$.
These bounds follow from boundedness when $s=1/p$, and from
$B^s_{p,\infty}([0,1])\hookrightarrow C^{s-1/p}([0,1])$
and the vanishing endpoint values when $s>1/p$.

At the critical summability index $q=1$, however, vanishing endpoint
values alone do not ensure that the zero extension belongs to
$B^{1/p}_{p,1}(\mathbb R)$. Hence the second equivalence in
\eqref{eq: besov wavelet} is used only on $\mathbb R$; in particular,
\[
\sum_{j\ge0}A_j^{(p)}<\infty
\quad\Longrightarrow\quad
x\in B^{1/p}_{p,1}([0,1]).
\]}

The following Lemma is a preliminary for the Besov interpretation in Proposition \ref{prop:besov-criterion}.

\begin{lemma}\label{lem:hardy-equivalence}
Let $\beta\in(0,1]$,  $\theta >0$, and let $(a_j)_{j\geq0}$ be a sequence of non-negative numbers.
Then
\[
\sup_{J\geq0}2^{-\beta\theta J}
\sum_{j=0}^{J}2^{\theta j}a_j < \infty
\qquad\Longleftrightarrow\qquad
\sup_{J\geq0}
2^{(1-\beta)\theta J}a_J< \infty.
\]
\end{lemma}

\begin{proof}
Define
\[
F_\beta(J) := 2^{-\beta\theta J} \sum_{j=0}^{J}2^{\theta j}a_j, \qquad J\geq0.
\]
The first implication is immediate: since all terms are non-negative, one has
\[
F_\beta(J)
=
2^{-\beta\theta J}
\sum_{j=0}^{J}2^{\theta j}a_j
\geq
2^{-\beta\theta J}2^{\theta J}a_J
=
2^{(1-\beta)\theta J}a_J.
\]
Conversely, assume that
\[
M:=\sup_{j\geq0} 2^{(1-\beta)\theta j}a_j<\infty.
\]
Then,
\[
F_\beta(J)= 2^{-\beta\theta J} \sum_{j=0}^{J}2^{\theta j}a_j
\leq M\,2^{-\beta\theta J} \sum_{j=0}^{J}2^{\theta j}2^{-(1-\beta)\theta j}
= M\,2^{-\beta\theta J}\sum_{j=0}^{J}2^{\beta\theta j} \leq M\, \frac{2^{\beta\theta}}{2^{\beta\theta}-1},
\]
uniformly in $J$. This proves the converse implication.
\end{proof}

\begin{prop}\label{prop:besov-criterion}
Let $p>1$ and $\beta\in(0,1]$ and $x\in C^0([0,1],\R)$. Let $\mathbb T=(\mathbb T^n)_{n\geq0}$ denote the dyadic partition sequence of $[0,1]$ and define
$$
s_\beta := 1-\beta\left(1-\frac1p\right).
$$
Then
$$
\sup_{n\geq0} \eta_{n,\beta}^{\mathbb T,(p)} <\infty
\quad\Longleftrightarrow\quad
x\in {B^{s_\beta}_{p,\infty}([0,1])}.
$$
\end{prop}

If the sequence of partition $\pi$ with vanishing mesh has uniform bounded gap \eqref{eq.bounded gap}, then there exists $K\geq0$ such that
$$
J_\beta^\pi(n+1)-J_\beta^\pi(n)\leq K,
\quad n\geq0.
$$ 
Since $\pi=(\pi^n)_{n\geq0}$ has vanishing mesh 
$(J_\beta^\pi(n))_{n\geq0}$ also tends to infinity. Consequently, there exists $K_\pi>0$ such that, for every integer $J\geq0$, one can find $n$ satisfying
$$
J\leq J_\beta^\pi(n)\leq J+K_\pi.
$$
The same property holds for the dyadic sequence $(J_\beta^{\mathbb T}(n))_{n\geq0}$ as well. Hence the two scale sequences satisfy the assumptions of Proposition~\ref{prop:partitioncomparable}. We therefore obtain
the following corollary.

\begin{cor}\label{cor:besov-bounded-gaps}
Let $p>1$, $\beta\in(0,1]$, and let
$\pi=(\pi^n)_{n\geq0}$ be a partition sequence with uniform bounded gap and vanishing mesh.
Then
$$
\sup_{n\geq0}\eta_{n,\beta}^{\pi,(p)}<\infty \quad\Longleftrightarrow\quad x\in {B^{s_\beta}_{p,\infty}([0,1])},
$$
where
$$
s_\beta = 1-\beta\left(1-\frac1p\right).
$$
\end{cor}

Corollary~\ref{cor:besov-bounded-gaps} shows that, within the class of
partition sequences with uniform bounded gap, the boundedness of the wavelet criterion is independent of the
particular choice of partition sequence.

Indeed, if $\pi$ and $\sigma$ are two such partition sequences, then
\[
\sup_n \eta_{n,\beta}^{\pi,(p)}<\infty
\qquad\Longleftrightarrow\qquad
x\in B^{s_\beta}_{p,\infty} ([0,1])
\qquad\Longleftrightarrow\qquad
\sup_m \eta_{m,\beta}^{\sigma,(p)}<\infty.
\]
Thus, in this class, the wavelet criterion depends only on the Besov
regularity of the path and not on the precise location of the partition
points.

\begin{rem}\label{rem: counterexample}
At the critical value $\beta=1$, one has
\[
s_1=\frac1p,
\]
and therefore
\[
\sup_n\eta_{n,1}^{\pi,(p)}<\infty
\qquad\Longleftrightarrow\qquad
x\in B^{1/p}_{p,\infty},
\]
for every partition sequence satisfying the assumptions of
Corollary~\ref{cor:besov-bounded-gaps}.

For every $\beta<1$, one has
\[
s_\beta>\frac1p.
\]
Hence the sufficient condition appearing in
Theorem~\ref{thm: eta to wavelet} requires a Besov regularity strictly
stronger than the critical exponent $1/p$.
\end{rem}

The following result shows that  the converse implication in Theorem~\ref{thm: eta to wavelet}
is false in general.

\begin{prop}\label{prop:fBm-counterexample}
Let $p\geq 2$ and let $B_H$ be a fractional Brownian motion with
Hurst parameter $H \in (1/p, 1)$. 
Set
\[
X(t)=B_H(t)-tB_H(1),\qquad t\in[0,1],
\]
and let $\mathbb T=(\mathbb T^n)_{n\geq0}$ be the dyadic partition
sequence. Then, almost surely,
\[
X\in\mathcal X_{\mathbb T}^p.
\]
Moreover, for every
\[
0<\beta<\frac{1-H}{1-\frac1p},
\]
one has
\[
\sup_{n\geq0}\eta_{n,\beta}^{\mathbb T,(p)}=+\infty \quad\text{a.s.}
\]
\end{prop}

\begin{proof}
Since $H>1/p$, we may choose $\alpha\in(1/p,H)$. Almost surely, the sample paths of $B_H$ belong to
$C^\alpha([0,1])$. The same is therefore true for $X$. Consequently,
\[
[X]_{\mathbb T^n}^{(p)}(1)
\leq C(\omega)^p
\sum_{k=0}^{2^n-1} 2^{-\alpha pn}
=
C(\omega)^p2^{-n(\alpha p-1)}.
\]
Since $\alpha p>1$, it follows that
\[
X\in\mathcal X_{\mathbb T}^p
\qquad\text{a.s.}
\]

We now study the wavelet criterion. Let us fix \[
0<\beta<\frac{1-H}{1-\frac1p}.
\] 
Then, by definition of $s_\beta$, one has 
$$
s_\beta
= 1-\beta\left(1-\frac1p\right)>H.
$$ 
Using Proposition~2 of Rosenbaum \cite{rosenbaum2009} applied with $r=H$ and $\alpha=1$ (since the increment standard deviation of $B_H$ is $\sigma(h)=h^H$), since $p\geq2$ and $Hp>1$, we obtain
\[
B_H\notin B^{s_\beta}_{p,\infty}
\qquad\text{a.s.}
\]

On the other hand,
\[
t\longmapsto tB_H(1)
\]
is affine and therefore belongs to $B^{s_\beta}_{p,\infty}([0,1])$, since $s_\beta<1$. Hence
\[
X=B_H-tB_H(1) \notin B^{s_\beta}_{p,\infty}([0,1])
\qquad\text{a.s.}
\]
Proposition~\ref{prop:besov-criterion} implies then that
\[
\sup_{n\geq0}\eta_{n,\beta}^{\mathbb T,(p)}=+\infty\qquad\text{a.s.}
\]
\end{proof}

\begin{rem}
Proposition \ref{prop:fBm-counterexample} can also be derived from the results of \cite{cont2026proughness}. As a consequence of \cite[Theorem 6.5]{cont2026proughness}, $B_H$ is almost surely $\frac1H$-rough. Since $X$ is obtained from $B_H$ by adding an affine function, \cite[Proposition 3.10(ii)]{cont2026proughness} implies that $X$ is also almost surely $\frac1H$-rough. Furthermore, by \cite[Lemma~3.2]{cont2026proughness}, we have $X\notin B^{H}_{1/H,1}([0,1])$. As $B^{s}_{p,\infty}([0,1])\subset B^{s}_{1/H,\infty}([0,1])\subset B^{H}_{1/H,1}([0,1])$ for $p>1/H$ and $s>H$, it follows that $X\notin B^{s}_{p,\infty}([0,1])$ for every $s>H$, and Proposition~\ref{prop:besov-criterion} concludes the proof. 
\end{rem}

\subsection{The reversed wavelet criteria}\label{sec: reversed}

In \cite[Proposition 4.2 and Theorem 4.3]{das2025}, the authors characterized membership in the generalized $p$-th variation class in terms of $\ell^p$-norms of partition-dependent Schauder coefficients. The wavelet criterion considered here, however, does not yield such a characterization without additional assumptions. Proposition \ref{prop:fBm-counterexample} shows that the implication of Theorem \ref{thm: eta to wavelet} cannot be reversed: for fractional Brownian motion with $H>1/p$ the path lies in $\mathcal X^p_{\mathbb T}$, while $\sup_n\eta^{\mathbb T,(p)}_{n,\beta}=\infty$ for all sufficiently small $\beta$. The reason is transparent from Remark \ref{rem: counterexample}: for $\beta<1$ the finiteness of $\eta^{\pi,(p)}_{n,\beta}$ is a Besov condition at smoothness $s_\beta>1/p$, strictly above the critical index $1/p$, and finite $p$-th variation does not force any regularity above the critical index. The only candidate for a converse is therefore the endpoint $\beta=1$, where $s_1=1/p$. In this section we show that at the endpoint the converse does hold. For balanced complete refining sequences, the $p$-th variation $\pi$ control the quantity $\eta^{\pi,(p)}_{n}:=\eta^{\pi,(p)}_{n,1}$, and as a consequence the partition independent $\ell^p$ type norm of Wavelet coefficients $A^{(p)}_j$. 

\begin{thm}\label{Thm: p-var to eta reversed}
{Let $p>1$ and let $\pi=(\pi^n)_{n\geq0}$ be a balanced and complete refining sequence of partitions of $[0,1]$ with vanishing mesh. Then there exists a constant $C>0$ such that, for every $x\in C^0([0,1])$,}
$$\limsup_{n\to \infty} \eta^{\pi, (p)}_n \leq C \limsup_{n\to\infty}[x]^{(p)}_{\pi^n}(1).$$
{In particular, 
$$
\mathcal{X}^p_\pi \subset B^{1/p}_{p, \infty}([0,1]).
$$}
\end{thm}
\begin{proof}
The first assertion  is a consequence of Lemma \ref{lem: eta bounded A_j} and Proposition \ref{prop:reverse-gen} described below. {Now let $x\in\mathcal X_\pi^p$. By definition, $\limsup_{n\to\infty}[x]_{\pi^n}^{(p)}(1)<\infty$ and the first assertion therefore implies that  $\sup_n\eta_n^{\pi,(p)}<\infty$.
Since every complete refining partition sequence has uniformly bounded gaps, we can apply Corollary~\ref{cor:besov-bounded-gaps} with $\beta=1$ to obtain
$x\in B^{1/p}_{p,\infty}([0,1])$.}
\end{proof}

Before proving Theorem \ref{Thm: p-var to eta reversed}, let us first introduce/recall few notations. For the case $\beta = 1$ for notational convenience we will write $J^\pi := J^\pi_1$, i.e. 
\begin{align}\label{def: J_1}
 J^\pi(n):= J^\pi_1(n) =  \left\lfloor  \log_2\left(\frac{1}{|\pi^n|}\right)\right\rfloor\in\mathbb N.
\end{align}
Define corresponding to \eqref{eq: eta} for $\beta=1$,
\[\eta_n^{\pi,(p)}:=|\pi^n|^{p-1}\Big(\sum_{j=0}^{J^\pi(n)}2^{j\theta}A^{(p)}_j\Big)^p,\]
where $A^{(p)}_j$, the partition free wavelet contribution, is defined in \eqref{Eq: A_j}. We will now show that $ \eta_n^{\pi,(p)}$ is bounded above by $A^{(p)}_j$ (Lemma \ref{lem: eta bounded A_j}) and then $A^{(p)}_j$'s are bounded above by generalized $p$-th variation along $\pi$ (Proposition \ref{prop:reverse-gen}).
\begin{lemma}\label{lem: eta bounded A_j}
Let $p>1$, $\theta:=1-\frac1p$, and let $\pi$ be a sequence of partitions of $[0,1]$ with vanishing mesh. Let $J^\pi(n)$ as in \eqref{def: J_1} and $A^{(p)}_j$ as in \eqref{Eq: A_j}. Then
\[
\limsup_{n\to\infty}\eta_n^{\pi,(p)}\;\le\;\frac{1}{(1-2^{-\theta})^{p}}\;\limsup_{j\to\infty}(A^{(p)}_j)^{\,p}.
\]
\end{lemma}

\begin{proof}[Proof of Lemma \ref{lem: eta bounded A_j}]
Since \eqref{def: J_1} implies $|\pi^n|\le2^{-J^\pi(n)}$, we have $|\pi^n|^{\theta}2^{J^\pi(n)\theta}\le1$ and hence
\[
\big(\eta_n^{\pi,(p)}\big)^{1/p}=|\pi^n|^{\theta}\sum_{j=0}^{J^\pi(n)}2^{j\theta}A^{(p)}_j
\le\sum_{j=0}^{J^\pi(n)}2^{-(J^\pi(n)-j)\theta}A^{(p)}_j
=\frac{1}{1-2^{-\theta}}\sum_{j=0}^{\infty}a_{n,j}A^{(p)}_j,
\]
where
\[
a_{n,j}:=
\begin{cases}
(1-2^{-\theta})\,2^{-(J^\pi(n)-j)\theta}, & 0\le j\le J^\pi(n),\\[2pt]
0, & j>J^\pi(n).
\end{cases}
\]
Now we apply (generalized) Silverman--Toeplitz theorem \cite[Lemma 4.8]{das2025} to conclude the proof.
\end{proof}

\begin{prop}\label{prop:reverse-gen}
Consider $p>1$ and $x\in C^0([0,1])$. Let  $\pi$ be a balanced and complete refining sequence of partitions of $[0,1]$. Denote, 
\begin{align}\label{eq:rho}
    \rho:=(1+a)^{-\min\left\{\frac1p,\,1-\frac1p\right\}}\in(0,1) \; \text{ and } \; n(j):=\max\{m:|\pi^m|\ge2^{-j}\}.
  \end{align}
Then there is a constant $C_1$, independent of $j$ and $x$, such that for every $j\ge 0$
\begin{equation}\label{eq:main- converse 1}
A^{(p)}_j\;\le\;C_1\sum_{m\ge0}\rho^{\,|m-n(j)|}\Big([x]^{(p)}_{\pi^{m+1}}(1)\Big)^{1/p} .
\end{equation}
In particular
\begin{equation}\label{eq:main-converse 2}
\limsup_{j\to\infty}\left(A^{(p)}_j\right)^{\,p}\;\le\;\Big(\frac{2C_1}{1-\rho}\Big)^{p}\limsup_{n\to\infty}[x]^{(p)}_{\pi^n}(1).
\end{equation}
\end{prop}

\section{Invariance of Besov, \texorpdfstring{$p$}{p}-variation and 
\texorpdfstring{$p$}{p}-th variation index}\label{sec: invariance}

{
The generalized $p$-th variation of a continuous path may depend strongly on the chosen sequence of partitions. In particular, membership in $\mathcal X_\pi^p$ need not be preserved when the partition sequence is changed. However, the critical exponent separating bounded and unbounded variation may exhibit a much stronger form of stability.

The results of the preceding sections provide a natural way to investigate this phenomenon through Besov regularity. On the one hand, Theorem~\ref{Thm: p-var to eta reversed} shows that, for balanced and complete refining partition sequences,
\[
\mathcal X_\pi^p \subset B^{1/p}_{p,\infty}([0,1]).
\]
On the other hand, the classical embedding of
$B^{1/p}_{p,1}([0,1])$ into the space of paths
with finite $p$ variation yields
\[
B^{1/p}_{p,1}([0,1])
\subset \mathcal V_{p\text{-var}}
\subset \mathcal X_\pi^p.
\]
These inclusions reveal a close connection between generalized $p$-th variation and Besov regularity at the critical smoothness  $1/p$.
Although these Besov spaces are different, we show  that they determine the same critical index for paths with positive Hölder regularity.

More precisely, we identify the critical Besov index with both the classical variation index and the variation index along any balanced refining partition sequence with vanishing mesh and bounded gap.
The equality between the latter two indices was established in \cite{kim2026}; our contribution is to provide an intrinsic characterization of their common value through Besov regularity and wavelet coefficients.}

\begin{prop}\label{prop: invariance across partition}
Let $p>1$ and let $\sigma$ be a balanced sequence of partitions of $[0,1]$ with vanishing mesh, and let $x\in C^0([0,1])$.
\begin{enumerate}
\item[(i)] If the following partition independent condition  holds
$$\sum_{j\ge0}A^{(p)}_j<\infty,$$ then $x\in V^p_\sigma$ with $[x]^{(p)}_\sigma\equiv0$; in particular $x\in\mathcal X^p_\sigma$. 
\item[(ii)] Let $\pi$ be a balanced and complete refining
sequence of partitions of $[0,1]$ with vanishing mesh.
If  $x\in\mathcal X^p_\pi\cap C^\alpha([0,1])$ for some $\alpha>0$, then 
$$
\sum_{j\ge0}A^{(r)}_j<\infty ,\qquad \forall r>p.
$$
Consequently, 
\[
x\in\mathcal X^p_\pi \cap C^\alpha \quad\Longrightarrow\quad x\in V^{r}_\sigma\ \text{ with } [x]^{(r)}_\sigma\equiv0\ \text{ for every } r>p.
\]
\end{enumerate}
\end{prop}

So combining Theorem \ref{thm: eta to wavelet}, Corollary \ref{cor:besov-bounded-gaps}, Theorem \ref{Thm: p-var to eta reversed} and Proposition~\ref{prop: invariance across partition} we get the following inclusion of Besov spaces.

\begin{cor}\label{cor: chain}
Let $p>1$ and let $\pi$ be a balanced and complete refining sequence of partitions of $[0,1]$. Then for every $s>\frac{1}{p}$,
\begin{equation}\label{eq: chain}
B^{s}_{p,\infty}([0,1])\subset   B^{1/p}_{p,1}([0,1])\ \subset\ V^p_\pi\ \subset\ \mathcal X^p_\pi\ \subset\ B^{1/p}_{p,\infty}([0,1]),
\end{equation}
and every $x\in B^{1/p}_{p,1}([0,1])$ satisfies $[x]^{(p)}_\pi\equiv0$. The second inclusion and the last assertion hold for every balanced sequence $\pi$ with vanishing mesh. The first inclusion is well-known in wavelet theory \cite[Chapter~6]{Meyer1993book}.
{For the second inclusion and the vanishing $p$-th variation, we use the classical embedding $B^{1/p}_{p,1}([0,1])\hookrightarrow \mathcal V_{p-var}$ (see \cite{BLS2006}) together with the density of smooth functions in $B^{1/p}_{p,1}([0,1])$. Indeed, by continuity of this embedding, the classical $p$ variation of the approximation error tends to zero, while smooth functions have vanishing discrete $p$-th variation along any partition sequence with vanishing mesh. In particular, these conclusions do not require zero extension in $B^{1/p}_{p,1}(\mathbb R)$.}
\end{cor}
\begin{rem}\label{Rem: clain}
We would also like to highlight that such inclusions of Besov spaces and classical $p$-variation spaces have already been well explored in the literature \cite{BLS2006}. Combining with  \eqref{eq: chain} we get,
\begin{align}\label{eq:besov-chain}
    B^{1/p}_{p,1}([0,1])\ \subset\ \mathcal V_{p-var}\ \subset\ \mathcal X^p_\pi\ \subset\ B^{1/p}_{p,\infty}([0,1]).
\end{align}
Note that $V^p_\pi$ and $\mathcal V_{p\text{-var}}$ have different definitions: the former requires convergence of the discrete $p$-th variations along one prescribed sequence, while the latter requires a uniform bound over all finite partitions.
\end{rem}

\begin{rem}
The class $\mathcal R_p([0,1])$ of $p$-rough paths introduced in \cite[Definition 3.1]{cont2026proughness} satisfies $\mathcal R_p([0,1])\subset V^p_{\mathbb T}\subset\mathcal X^p_{\mathbb T}$, while neither $V^{p}_{\mathbb T}$ nor $\mathcal R_p([0,1])$ is comparable with $\mathcal V_{p\text{-var}}$ in terms of inclusion.  We also note that $\mathcal R_p([0,1])$ is defined through uniform convergence of the discrete $p$-th variations over all sufficiently fine shifted uniform grids, whereas \eqref{eq: chain} holds for general balanced and complete refining sequences of partitions.
\end{rem}

The preceding inclusions suggest that, although generalized $p$-th variation may depend on the partition sequence, its critical exponent can be described in terms of intrinsic Besov regularity. For $x\in C^0([0,1])$, recall the variation index along $\pi$,
\[
p^\pi(x) := \inf\left\{ p\geq1: \limsup_{n\to\infty}[x]_{\pi^n}^{(p)}(1)=0 \right\},
\]
and define the classical variation index by
\[
p_{\mathrm{var}}(x) := \inf\left\{ p\geq1: \|x\|_{p\text{-var}}<\infty
\right\}.
\]
Similarly, for $1\leq q\leq\infty$, define the critical Besov index
\[
p_{\mathrm{Besov},q}(x) := \inf\left\{
p>1: x\in B^{1/p}_{p,q}([0,1]) \right\}.
\]
As usual, we adopt the convention $\inf\emptyset=\infty$. Our main result identifies these indices for paths
with positive Hölder regularity.

\begin{thm}\label{thm: index equality}
Let $\pi$ be a balanced, refining sequence of partitions of $[0,1]$ with vanishing mesh and bounded gap \eqref{eq.bounded gap}. Then for every $x\in C^0([0,1])$,
\begin{equation}\label{eq: index squeeze}
\pbesov{\infty}(x)\ \le\ p^\pi(x)\ \le\ p_{\mathrm{var}}(x)\ \le\ \pbesov{1}(x).
\end{equation}
If moreover $x\in C^\alpha([0,1])$ for some $\alpha>0$, then all these indices coincide:
\[
p^\pi(x)=p_{\mathrm{var}}(x){=p_{\mathrm{Besov},q}(x),\qquad 1\le q\le\infty}.
\]
In particular, for such $x$, the variation index $p^\pi(x)$ is the same for all partition sequences $\pi$ in this class and is determined fully by the wavelet coefficients of $x$.
\end{thm}

\begin{proof}[Proof of Theorem \ref{thm: index equality}]
Since $|\pi^n|\downarrow 0$, there is a subsequence $\tau = (\pi^{\ell_n})_n$ of $\pi$ which is balanced and complete refining. One possible way of defining such $\ell_n$ is simply,
$$\ell_0:=0, \qquad \ell_{n+1}:=\min\{m>\ell_n \;\big |\;|\pi^m|\le\tfrac{1}{1+a}|\pi^{\ell_n}|\},$$
for any choice of $a>0$. {Indeed, if $K$ is the bounded gap constant, then $1+a\le |\tau^n|/|\tau^{n+1}|\le K(1+a)$. Balance is inherited from $\pi$, and these two bounds imply that the number of intervals of $\tau^{n+1}$ contained in any interval of $\tau^n$ is uniformly bounded. Hence $\tau$ is complete refining.} Since $\tau$ is a subsequence of $\pi$, we have, for every $q>1$,
\[x\in \mathcal X^q_\pi\implies x\in \mathcal X^q_\tau.\]
{Moreover, vanishing variations remain vanishing along a subsequence, so $p^\tau(x)\le p^\pi(x)$.}
Since $\tau$ is balanced and complete refining, Remark \ref{Rem: clain} gives, for every $q>1$,
\[B^{1/q}_{q,1}([0,1])\ \subset\ \mathcal V_{q-var}\ \subset\ \mathcal X^q_\tau\ \subset\ B^{1/q}_{q,\infty}([0,1]).\]
Moreover $\mathcal V_{q-var}\subset\mathcal X^q_\pi$, as $[x]^{(q)}_{\pi^n}(1)\le\|x\|^q_{q\text{-var}}$ for every $n$. {For $r>q$, bounded classical $q$-variation also yields $[x]^{(r)}_{\pi^n}(1)\le \omega_x(|\pi^n|)^{r-q}\|x\|_{q-var}^q\to0$, so $p^\pi(x)\le p_{\mathrm{var}}(x)$.} Taking the infimum over $q$ we get,
\[
\pbesov{\infty}(x)\ \le\ p^\tau(x)\ \le\ p^\pi(x)\ \le\ p_{\mathrm{var}}(x)\ \le\ \pbesov{1}(x),
\]
which proves \eqref{eq: index squeeze}.

\par Now let $x\in C^\alpha([0,1])$ for some $\alpha>0$. Fix $0<\alpha_0<\min\{\alpha,1\}$. Then $\pbesov{\infty}(x)<\infty$, since $x\in B^{1/q}_{q,\infty}([0,1])$ whenever $q>1$ and $1/q<\alpha$. Let $q>\pbesov{\infty}(x)$. By the definition of the infimum and the monotonicity of the $\ell^q$ norms, we can choose $q_0$ with $p_{\mathrm{Besov},\infty}(x)<q_0<q$ and $x\in B^{1/q_0}_{q_0,\infty}([0,1])$. Then $\sup_j A_j^{(q_0)}<\infty$ and since $A_j^{(q)}\le A_j^{(q_0)}$, we also have $\sup_jA_j^{(q)}<\infty$. So, for all $r>q$ we first use H\"older inequality and then use the bound \eqref{eq: bound c_jk} to get,
\[
\big(A^{(r)}_j\big)^r\le\Big(\sup_k|c_{j,k}|\Big)^{r-q}\big(A^{(q)}_j\big)^q
\lessapprox \Big(\sup_{i\ge0}A^{(q)}_i\Big)^{q}\,2^{-\alpha_0(r-q)j}.
\]
So $\sum_{j\ge0}A^{(r)}_j<\infty$. As a consequence of \eqref{eq: besov wavelet} {we have $y\in B^{1/r}_{r,1}(\mathbb R)$, and by restriction and the smoothness of $\tilde x$,} one then has  $x\in B^{1/r}_{r,1}([0,1])$ and hence $\pbesov{1}(x)\le r$. Letting $r\downarrow q\downarrow\pbesov{\infty}(x)$ we get $\pbesov{1}(x)\le\pbesov{\infty}(x)$, so all the inequalities above are equalities. {Since $B^{1/r}_{r,1}([0,1])\subset B^{1/r}_{r,q}([0,1])\subset B^{1/r}_{r,\infty}([0,1])$ for every $1\le q\le\infty$, we also have
\[
\pbesov{\infty}(x)\le p_{\mathrm{Besov},q}(x)\le\pbesov{1}(x).
\]}
Since $\pbesov{\infty}(x)$ does not depend on $\pi$, neither does $p^\pi(x)$, concluding the claim.
\end{proof}

\begin{rem}
{For paths with positive H\"older regularity, Theorem~\ref{thm: index equality} recovers the equality between the variation index along $\pi$ and the classical variation index established in \cite[Theorem~2.1]{kim2026}. Our result complements this equality by identifying their common value with the critical Besov indices on $[0,1]$, via wavelet coefficients independent of the partition sequence.}
\end{rem}

\section{A pathwise change of variable formula in $B^{1/p}_{p,\infty}$}\label{sec: ito}

F\"ollmer's pathwise \ito formula and its higher-order versions \cite{ruhong-rama2024,perkowski2019} are obtained for $x\in V^p_\pi$ along a fixed sequence of partitions $\pi$: they require the discrete $p$-th variations of $x$ to converge along $\pi$, and both the pathwise integral and the correction term are defined as limits along $\pi$. In general these limits heavily depend on the choice of $\pi$ \cite{freedman}, so that these results do not allow one to compare the formulas obtained along two different sequences of partitions. In fact for  H\"older contiunous paths in $B^{1/p}_{p,\infty}([0,1])$, the $p$-th variation need not exist along a given sequence. We nevertheless show that a change of variable formula holds at every order $r>p$ i.e. the compensated Riemann sums of order $r$ converge along every sequence of partitions with vanishing mesh, and to the same limit. The resulting pathwise integral is therefore independent of the sequence of partitions. This is in the spirit of rough path theory, where the integral is a limit of compensated Riemann sums along arbitrary partitions with vanishing mesh \cite{frizhairer2020}; here the order of the compensation is determined by the critical Besov exponent $p$, and not by the H\"older exponent or $p$-th variation of $x$.

For $m\in\N$, $\gamma\in(0,1]$ and a compact interval $K\subset\R$, we denote the $\gamma$-H\"older constant of $g:\R\to\R$ on $K$ by
\[
\|g\|_{C^{\gamma};K}:=\sup_{u\neq v\in K}\frac{|g(u)-g(v)|}{|u-v|^{\gamma}},
\]
and by $C^{m,\gamma}_{\mathrm{loc}}(\R)$ the space of functions $f\in C^{m}(\R)$ such that $\|f^{(m)}\|_{C^{\gamma};K}<\infty$ for every compact interval $K$. The following theorem shows that the pathwise integral defined in terms of compensated Riemann sums (in the same sprite as \cite{ruhong-rama2024, perkowski2019}) does not depend on the sequence of partitions along which the sums are taken.
 
\begin{thm}\label{thm: chain rule}
Let $p>1$ and $x\in B^{1/p}_{p,\infty}([0,1])\cap C^{\alpha}([0,1])$ for some $\alpha>0$. Let $r>p$, and set $m_r:=\lceil r\rceil-1$ and $\gamma_r:=r-m_r\in(0,1]$. Then, for every sequence of partitions $\sigma=(\sigma^n)_{n\ge0}$ of $[0,1]$ with vanishing mesh, $\sigma^n=\{0=s^n_0<\dots<s^n_{N(\sigma^n)}=1\}$, and every $f\in C^{m_r,\gamma_r}_{\mathrm{loc}}(\R)$, 
\begin{equation}\label{eq: chain rule}
f\big(x(t)\big)-f\big(x(0)\big) = \int_0^t f'(x(u))\, d x(u)
\end{equation}
where
\begin{align}\label{eq: integral}
\int_0^t f'(x(u))\, d x(u) :=\lim_{n\to\infty}\sum_{\ell=0}^{N(\sigma^n)-1} \mathbf{1}_{\{s^n_{\ell+1}\le t\}}\sum_{k=1}^{m_r} \frac{f^{(k)}\big(x(s^n_\ell)\big)}{k!}\, \big(x(s^n_{\ell+1})-x(s^n_\ell)\big)^{k}.\end{align} 
The limit exists uniformly in $t\in[0,1]$.
In particular, the limit does not depend on the sequence of partitions.
\end{thm}
 
\begin{proof}
We will first show that the $r$-th variation vanishes for any $r>p$. To show this first  fix $p<r_0<r$ and $0<\alpha_0<\min\{\alpha,1\}$. Since $x\in B^{1/p}_{p,\infty}([0,1])$, we have $\sup_{j\ge0}A^{(p)}_j<\infty$ by \eqref{eq: besov wavelet}. As in the proof of Theorem~\ref{thm: index equality}, H\"older's inequality and the bound \eqref{eq: bound c_jk} give
\[
\big(A^{(r_0)}_j\big)^{r_0}\le\Big(\sup_k|c_{j,k}|\Big)^{r_0-p}\big(A^{(p)}_j\big)^p
\lessapprox \Big(\sup_{i\ge0}A^{(p)}_i\Big)^{p}\,2^{-\alpha_0(r_0-p)j},
\]
so that $\sum_{j\ge0}A^{(r_0)}_j<\infty$ for all $r_0>p$. By \eqref{eq: besov wavelet} and restriction, $x\in B^{1/r_0}_{r_0,1}([0,1])$, hence $\|x\|_{r_0-var}<\infty$ by the embedding $B^{1/r_0}_{r_0,1}([0,1])\hookrightarrow\mathcal V_{r_0-var}$ of \cite{BLS2006}. Therefore
\[
[x]^{(r)}_{\sigma^n}(1)\le\omega_x\big(|\sigma^n|\big)^{r-r_0}\,\|x\|_{r_0-var}^{r_0}
\xrightarrow[n\to\infty]{}0 ,
\]
where $\omega_x$ denotes the modulus of continuity of $x$.
 
\par We will now use Taylor expansion to show the change of variable formula holds. Let $K:=x([0,1])$ and, for $t\in[0,1]$, let $t_n:=\max\{s\in\sigma^n:\ s\le t\}$. Denote by $S_n(t)$ the sum on the right-hand side of \eqref{eq: integral}. Applying Taylor's formula with integral remainder at order $m_r$ on each interval of $\sigma^n$ and summing, as in the proof of \cite[Theorem~1.5]{perkowski2019}, one obtains
\begin{align*}
    \Big| f\big( & x(t_n)\big)-f\big(x(0)\big)-S_n(t)\Big|
\\&=\Big|\sum_{\ell=0}^{N(\sigma^n)-1}\mathbf{1}_{\{s^n_{\ell+1}\le t\}}\,\frac{\big(x(s^n_{\ell+1})-x(s^n_\ell)\big)^{m_r}}{(m_r-1)!}\\
&\qquad\hspace{2cm}\times\int_0^1(1-\lambda)^{m_r-1}\Big(f^{(m_r)}\big(x(s^n_\ell)+\lambda\big(x(s^n_{\ell+1})-x(s^n_\ell)\big)\big)-f^{(m_r)}\big(x(s^n_\ell)\big)\Big)\,d\lambda \Big| 
\\&
\le \frac{1}{m_r!}\,\|f^{(m_r)}\|_{C^{\gamma_r};K}\;[x]^{(r)}_{\sigma^n}(t)\\&
\le \frac{1}{m_r!}\,\|f^{(m_r)}\|_{C^{\gamma_r};K}\;[x]^{(r)}_{\sigma^n}(1),
\end{align*}
which tends to zero uniformly in $t$ by first part. Moreover $|t-t_n|\le|\sigma^n|\to0$ and $f\circ x$ is uniformly continuous, so $f(x(t_n))\to f(x(t))$ uniformly in $t$. This proves \eqref{eq: chain rule}. 
\par In particular, note that the LHS of \eqref{eq: chain rule} does not depend on the choice of partition $\sigma$ and any $\sigma$ with vanishing mesh works for the above argument.
\end{proof}

\begin{rem}
In \cite[Theorem 2.7]{ruhong-rama2024} as well as \cite[Theorem 1.5]{perkowski2019}, the integral defined via limit of compensated Riemann sums may depend on the choice of partition.  In fact, both theorems assume that $x\in V_\pi^p([0,1])$ for a given partition sequence $\pi$. However, membership in $V_\pi^p([0,1])$ does not necessarily imply membership in $V_\sigma^p([0,1])$ for another partition sequence $\sigma$. Even when $x$ belongs to both spaces, the corresponding limiting $p$-variations may differ \cite{freedman,davis2018}. Consequently, these results establish the existence of the pathwise integral and the corresponding chain rule along the prescribed partition sequence $\pi$, without guaranteeing their validity along other partition sequences. In contrast, our theorem assumes $x\in B^{1/p}_{p,\infty}([0,1])\cap C^\alpha([0,1])$, without requiring the existence of the $p$-th variation along any partition sequence. By Theorem~\ref{Thm: p-var to eta reversed}, this class contains $\mathcal X^p_\pi\cap C^{\alpha}([0,1])$, and in particular $V^p_\pi\cap C^{\alpha}([0,1])$, for every balanced and complete refining sequence $\pi$. 
The Besov assumption is equivalent to the partition-free condition $\sup_{j}A^{(p)}_j<\infty$ on the wavelet coefficients. Together with positive H\"older regularity, this ensures that the compensated Riemann sums defining the pathwise integral
\eqref{eq: integral} converge to the same limit along every sequence of partitions with vanishing mesh.
\end{rem}

Below we present a reformulated version of Theorem~\ref{thm: chain rule}. The
reformulation uses compensated sums of the critical order $\lfloor p\rfloor$,
instead of order $m_r$ with $r>p$ as in Theorem~\ref{thm: chain rule}.
\begin{cor}
Let $p>1$, $x\in B^{1/p}_{p,\infty}([0,1])\cap C^\alpha([0,1])$ for some $\alpha>0$ and $m = \lfloor p \rfloor$. Let $f \in C^{m,\gamma}_{loc}(\R)$ for some $\gamma\in(0,1]$ with $\gamma>p-m$. Then, for every sequence of partitions $\sigma=(\sigma^n)_{n\ge0}$ of $[0,1]$ with vanishing mesh, $\sigma^n=\{0=s^n_0<\dots<s^n_{N(\sigma^n)}=1\}$, 
\begin{equation}\label{eq: chain rule1}
f\big(x(t)\big)-f\big(x(0)\big) = \int_0^t f'(x(u))\, d x(u),
\end{equation}
where
\begin{align}\label{eq: integral1}
\int_0^t f'(x(u))\, d x(u) :=\lim_{n\to\infty}\sum_{\ell=0}^{N(\sigma^n)-1} \mathbf{1}_{\{s^n_{\ell+1}\le t\}}\sum_{k=1}^{m} \frac{f^{(k)}\big(x(s^n_\ell)\big)}{k!}\, \big(x(s^n_{\ell+1})-x(s^n_\ell)\big)^{k}.\end{align} 
The limit exists uniformly in $t\in[0,1]$.
In particular, the limit does not depend on the sequence of partitions.
\end{cor}

\begin{proof}
Apply Theorem~\ref{thm: chain rule} with $r := \lfloor p\rfloor + \gamma$, for which
$r > p$, $m_r = \lfloor p\rfloor$ and $\gamma_r = \gamma$.
\end{proof}

\section{Proofs}\label{sec: proof}
In this section, we will prove the main theorems of this manuscript. 
\subsection{Proof of Theorem \ref{thm: eta to wavelet}}
\begin{proof}[Proof of Theorem \ref{thm: eta to wavelet}]

We first estimate the contribution of all scales $j\leq J^\pi_\beta(n)$.
For every $j\geq0$, let
\[
X_j(t)=\sum_{k\in\mathbb Z}c_{j,k}\psi(2^jt-k),
\]
the contribution of the  wavelet coefficients at level $j$.
We have
\[
X_j(t_{\ell+1}^n)-X_j(t_\ell^n) = \sum_{k\in K_{j,n,\ell}}c_{j,k} \left(\psi(2^jt_{\ell+1}^n-k)-\psi(2^jt_\ell^n-k)\right),
\]
where we denote the effective index set $K_{j,n,\ell}$ as follows. 
\[
K_{j,n,\ell}:=\left\{k\in\mathbb Z:\psi(2^jt_{\ell+1}^n-k)-\psi(2^jt_\ell^n-k)\neq0\right\}.
\]
Since $\operatorname{supp}(\psi)\subset[0,R]$, for every fixed $t\in [0,1]$, $\psi(2^jt-k)\neq0 \implies 2^jt-k \in \supp(\psi) \subseteq [0,R]$. So there are at most $ \lfloor R \rfloor +1$ integers $k$ such that $\psi(2^jt-k)\neq0$. Since $k\in K_{j,n,\ell}$ implies that at least one of $\psi(2^jt_\ell^n-k)$ and $\psi(2^jt_{\ell+1}^n-k)$ is non-zero, we have
\[
\#K_{j,n,\ell}\leq 2( R+1) \qquad \text{ for all } j,n,\ell.
\]
Moreover, by the mean value theorem,
\[
\left|\psi(2^jt_{\ell+1}^n-k)-\psi(2^jt_\ell^n-k)\right|
\leq \|\psi'\|_\infty 2^j|t_{\ell+1}^n-t_\ell^n|.
\]
On the other hand, the triangle inequality, gives $\left|\psi(2^jt_{\ell+1}^n-k)-\psi(2^jt_\ell^n-k)\right|
\leq 2\|\psi\|_\infty$.
Set \[
C_\psi := \max\left\{ \|\psi'\|_\infty, 2\|\psi\|_\infty \right\}.
\]
Combining the two previous estimates and using $|t_{\ell+1}^n-t_\ell^n|\leq |\pi^n|$, we obtain
\[
\left| \psi(2^jt_{\ell+1}^n-k)-\psi(2^jt_\ell^n-k) \right| \leq C_\psi \min\left\{2^j|t_{\ell+1}^n-t_\ell^n|,1
\right\}  \leq C_\psi \min\left\{ 2^j|\pi^n|,1 \right\}.
\]
Using Hölder's inequality and the uniform bound on the cardinality of
$K_{j,n,\ell}$, we obtain 
\begin{align*}
\left|
X_j(t_{\ell+1}^n)-X_j(t_\ell^n)
\right|^p
&\leq  C_\psi^p
\min\left\{2^j|\pi^n|,1\right\}^p
\bigl(\#K_{j,n,\ell}\bigr)^{p-1}
\sum_{k\in K_{j,n,\ell}}|c_{j,k}|^p\\
&\leq
C_\psi^p
\bigl(2(R+1)\bigr)^{p-1}
\min\left\{
2^j|\pi^n|,1
\right\}^p
\sum_{k\in K_{j,n,\ell}}|c_{j,k}|^p.
\end{align*}
We now sum over the intervals of the finite partition $\pi^n$. Fix $j$ and $k$, and denote
\[
S_{j,k}=\operatorname{supp}(\psi(2^j\cdot-k)).
\]
Since $\operatorname{supp}(\psi)\subset[0,R]$, the length of $S_{j,k}$ is bounded by $R2^{-j}$. If $k\in K_{j,n,\ell}$, then at least one of the two points $t_\ell^n$ and $t_{\ell+1}^n$ belongs to $S_{j,k}$. Since two consecutive points of the partition are separated by at least $\underline{\pi^n}$, the number of partition points of $\pi^n$ contained in $S_{j,k}$ is bounded above by
\[
\frac{R2^{-j}}{\underline{\pi^n}} +2.
\]
Since the sequence of partitions is balanced, we have 
\[ 
\#\{\ell:k\in K_{j,n,\ell}\} \leq 2 \, \#\{\ell:t_\ell^n\in S_{j,k}\} \leq 2 \left(\frac{cR2^{-j}}{|\pi^n|} +2 \right)
\leq
(2cR + 4) \max\left\{ \frac{2^{-j}}{|\pi^n|},1\right\}.
\]%
Set $C_{p,\psi,R,c}:=C_\psi^p\bigl(2(R+1)\bigr)^{p-1}(2cR+4)$.
Then, we obtain 
\begin{align}\label{Eq:pvar bound by A_j}
\sum_{\ell=0}^{N(\pi^n)-1}\left|X_j(t_{\ell+1}^n)-X_j(t_\ell^n)\right|^p
& \leq C_{p,\psi,R,c} \max\left\{ \frac{2^{-j}}{|\pi^n|},1\right\} \min\left\{2^j|\pi^n|,1\right\}^p \sum_{k \in \Z}|c_{j,k}|^p\nonumber \\
& \leq C_{p,\psi,R,c} \min\left\{\left(2^j|\pi^n|\right)^{p-1},1\right\}\sum_{k \in \Z}|c_{j,k}|^p,
\end{align}
since $\min\{a,1\}^p  \max\{\frac{1}{a},1\}\leq \min\{1,a^{p-1}\}$ for every $a>0$. We note that for all $j\leq J^\pi_\beta(n)$, $\min\left\{\left(2^j|\pi^n|\right)^{p-1},1\right\} \leq \left(2^j|\pi^n|\right)^{p-1}$. Hence,
\begin{align*}
\left(
\sum_{\ell=0}^{N(\pi^n)-1}
\left|X_j(t_{\ell+1}^n)-X_j(t_\ell^n)\right|^p
\right)^{1/p}
\lesssim
|\pi^n|^{1-\frac1p}
2^{j(1-\frac1p)}
\left(\sum_k|c_{j,k}|^p\right)^{1/p},
\end{align*}
where the implicit constant depends only on $p$, $\psi$, $R$ and the
balance constant $c$.

Let us now sum over the scales $j$. For every $j$ and $\ell$ we set
\[
a_{j,\ell} =  X_j(t_{\ell+1}^n)-X_j(t_\ell^n).
\]
Then
\[
\left(\sum_{\ell=0}^{N(\pi^n)-1}\left|\sum_{j=0}^{J^\pi_\beta(n)}\left(X_j(t_{\ell+1}^n)-X_j(t_\ell^n)\right)\right|^p\right)^{1/p}
=
\left(\sum_{\ell=0}^{N(\pi^n)-1}\left|\sum_{j=0}^{J^\pi_\beta(n)}a_{j,\ell}\right|^p\right)^{1/p}.
\]
For each fixed $j$, the sequence $(a_{j,\ell})_{\ell}$ can be seen as an element of $\ell^p$. Minkowski's inequality in $\ell^p$ gives
\[
\left(\sum_{\ell=0}^{N(\pi^n)-1}\left|\sum_{j=0}^{J^\pi_\beta(n)}a_{j,\ell}\right|^p\right)^{1/p}
\leq
\sum_{j=0}^{J^\pi_\beta(n)}
\left(\sum_{\ell=0}^{N(\pi^n)-1}|a_{j,\ell}|^p\right)^{1/p}.
\]
Therefore,
\begin{align*}
\left(\sum_{\ell=0}^{N(\pi^n)-1}\left|\sum_{j=0}^{J^\pi_\beta(n)}\left(X_j(t_{\ell+1}^n)-X_j(t_\ell^n)\right)\right|^p\right)^{1/p}
& \leq \sum_{j=0}^{J^\pi_\beta(n)}
\left(\sum_{\ell=0}^{N(\pi^n)-1}\left|X_j(t_{\ell+1}^n)-X_j(t_\ell^n)\right|^p\right)^{1/p}\\
& \lesssim |\pi^n|^{1-\frac1p}
\sum_{j=0}^{J^\pi_\beta(n)} 2^{j(1-\frac1p)} \left(\sum_k|c_{j,k}|^p\right)^{1/p}
\end{align*}
We will now show that the contribution of the scales $j>J^\pi_\beta(n)$ goes to zero as $n\to \infty$. We denote
\[
R_{n,\beta}(t) := \sum_{j>J^\pi_\beta(n)}\sum_{k\in\mathbb Z}c_{j,k}\psi(2^jt-k).
\]
Since {the zero extension of $y=x-\tilde x$ belongs to $C^\alpha(\mathbb R)$} and $\psi$ has at least one vanishing
moment, from \eqref{eq: bound c_jk} we get $|c_{j,k}|\lessapprox 2^{-j\alpha}$. Moreover, since $\psi$ is compactly supported, for every fixed $t$ and $j$ only a bounded number of wavelets $\psi(2^jt-k)$ are non-zero. Therefore,
\[
|R_{n,\beta}(t)|\lesssim\sum_{j>J^\pi_\beta(n)}2^{-\alpha j}\lesssim 2^{-\alpha J^\pi_\beta(n)}.
\]
Since the intervals of $\pi^n$ cover $[0,1]$, we have
$ 1\geq N(\pi^n)\,\underline{\pi^n}$. Using furthermore the balanced condition of the partition sequence, it follows that
\[
\left(\sum_{\ell=0}^{N(\pi^n)-1}|R_{n,\beta}(t_{\ell+1}^n)-R_{n,\beta}(t_\ell^n)|^p\right)^{1/p}
\lesssim N(\pi^n)^{1/p}2^{-\alpha J^\pi_\beta(n)} \leq \left(\frac{c}{|\pi^n|} \right)^{1/p} 2^{-\alpha J^\pi_\beta(n)}.
\]
From the definition of $J^\pi_\beta(n)$, we know that $2^{-\beta(J^\pi_\beta(n)+1)} < |\pi^n|$, so that
\begin{align*}
\left(\sum_{\ell=0}^{N(\pi^n)-1}|R_{n,\beta}(t_{\ell+1}^n)-R_{n,\beta}(t_\ell^n)|^p\right)^{1/p}
&\lesssim 2^{-(\alpha-\beta/p)J^\pi_\beta(n)}
\end{align*}
where the implicit constant is independent of $\beta\in(0,1)$.  
Since $\alpha>\beta/p$ by assumption, the contribution of the scales $j>J^\pi_\beta(n)$ tends to zero as $n\to\infty$.

Combining the low-frequency part $g$, the scales $j\leq J^\pi_\beta(n)$ and the remainder $j>J^\pi_\beta(n)$, Minkowski's inequality gives
\[
\begin{aligned}
[x]_{\pi^n}^{(p)}(1)^{1/p}
&\lesssim \big(|x(1)-x(0)|+\|g'\|_{L^\infty}\big)|\pi^n|^{1-\frac1p}\\
&\quad+|\pi^n|^{1-\frac1p}\sum_{j=0}^{J^\pi_\beta(n)} 2^{j(1-\frac1p)}
\left(\sum_k|c_{j,k}|^p\right)^{1/p}
+2^{-(\alpha-\beta/p)J^\pi_\beta(n)}.
\end{aligned}
\]
Since $\alpha>\frac{\beta}{p}$, we finally obtain
\[
\limsup_{n\to\infty}[x]_{\pi^n}^{(p)}  \lesssim
\limsup_{n\to\infty}\eta_{n,\beta}^{\pi,(p)}.
\]
\end{proof}



\subsection{Proof of Proposition \ref{prop:besov-criterion}}

\begin{proof}[Proof of Proposition \ref{prop:besov-criterion}]
Since $|\mathbb T^n|=2^{-n}$, one has $J^{\mathbb{T}}_\beta(n) = \left\lfloor \frac n\beta\right\rfloor$.  Hence,
we have
\[
\left( \eta_{n,\beta}^{\mathbb T,(p)} \right)^{1/p}
\asymp
2^{-\beta(1-\frac1p) J^\T_\beta(n)} \sum_{j=0}^{J^\T_\beta(n)} 2^{(1-\frac1p) j}A^{(p)}_j
\]
where $A^{(p)}_j$ is defined in \eqref{Eq: A_j}. Note that
\[
J^\T_\beta(n+1)-J^\T_\beta(n)\leq  \frac{1}{\beta}+1 .
\]
Hence, for every $J\geq0$, there exists $n$ such that
\[
J\leq J^\T_\beta(n)\leq J+ \frac{1}{\beta}+1.
\]
By the argument used in the proof of Proposition~\ref{prop:partitioncomparable}, for every $J$ and the above choice of $n$, we have
\[F_\beta(J)\le 2^{(1+\beta)(1-\frac1p)}F_\beta(J^\T_\beta(n)).\]
The reverse inequality between the corresponding suprema is immediate. Thus
\[
\sup_{n\geq0}F_\beta(J^\T_\beta(n))<\infty
\qquad\Longleftrightarrow\qquad
\sup_{J\geq0}F_\beta(J)<\infty,
\]
where
\[
F_\beta(J)
=
2^{-\beta(1-\frac1p)J}
\sum_{j=0}^J 2^{(1-\frac1p)j}A^{(p)}_j.
\]
By Lemma~\ref{lem:hardy-equivalence}, this is equivalent to $\sup_{J\geq0} 2^{(1-\beta)(1-\frac1p)  J}A^{(p)}_J <\infty$. Since
\[
(1-\beta)\left(1-\frac1p\right)
=
s_\beta-\frac1p,
\]
we obtain
\[
\sup_{n\geq0} \eta_{n,\beta}^{\mathbb T,(p)} <\infty
\qquad\Longleftrightarrow\qquad
\sup_{j\geq0} 2^{j(s_\beta-\frac1p)}A^{(p)}_j <\infty.
\]
This is exactly the classical wavelet characterization
of $B^{s_\beta}_{p,\infty}(\mathbb R)$  with the $L^\infty$ normalization used here \cite[Chapter~6, Section~10, (10.1)--(10.2)]{Meyer1993book}. {The equivalence with $x\in B^{s_\beta}_{p,\infty}([0,1])$ follows from the zero-extension observation preceding Lemma~\ref{lem:hardy-equivalence}.}
\end{proof}

\subsection{Proof of Proposition \ref{prop:reverse-gen}}

\begin{proof}[Proof of Proposition \ref{prop:reverse-gen}]
We keep the notation of Section~\ref{sec: defn}. Write
$V_{m+1}:=[x]^{(p)}_{\pi^{m+1}}(1)$, and denote by
$I^m_\ell=[t^m_\ell,t^m_{\ell+1}]$ the intervals of $\pi^m$.
For any interval $I\subset[0,1]$ and function $f$, write $\Delta_I f:=f(\sup I)-f(\inf I)$.
We also set
\[
S_{j,k}:=[k2^{-j},(k+R)2^{-j}]
\supset\operatorname{supp}(\psi_{j,k}).
\]
By the balanced and finitely refining assumptions, there exist constants
$c>1$ and $M\ge1$, independent of $m$, such that
\[
|I^m_\ell|\ge \frac{|\pi^m|}{c},
\qquad
\#\{J\in\pi^{m+1}:J\subset I^m_\ell\}\le M.
\]
We will use the following two counting facts, valid for every interval
$I\subset\mathbb R$:
\begin{align}
\#\{\ell:I^m_\ell\cap I\neq\emptyset\}
&\le \frac{c|I|}{|\pi^m|}+2,
\label{eq:count1}\\
\#\{k:S_{j,k}\cap I\neq\emptyset\}
&\le 2^j|I|+R+1.
\label{eq:count2}
\end{align}
All constants below depend only on $p$, the wavelet, and the constants
of balance and complete refinement. We divide the proof into four steps.

\medskip\noindent
\textit{Step 1: Decomposition into successive interpolations.}
Let $x_m$ be the piecewise linear interpolation of $x$ along $\pi^m$,
and set $g_m:=x_{m+1}-x_m$. Since $\pi^0=\{0,1\}$, we have
$x_0=\tilde x$, where $\tilde x$ is the affine function joining
$x(0)$ and $x(1)$. Hence
\[
y:=x-\tilde x=\sum_{m\ge0}g_m,
\]

with uniform convergence on $[0,1]$. Each $g_m$ vanishes at the
endpoints and is extended by zero outside $[0,1]$.
For $j\ge0$, $k\in\mathbb Z$, define
\[
c^{(m)}_{j,k}:=2^j\int_{\mathbb R}
g_m(t)\psi(2^jt-k)\,dt,
\qquad
A_{j,m}^{(p)}:=\Big(\sum_k|c^{(m)}_{j,k}|^p\Big)^{1/p}.
\]
Since $\sum_{m=0}^{N-1}g_m=x_N-\tilde x$, we have
\begin{align*}
\left|c_{j,k}-\sum_{m=0}^{N-1}c^{(m)}_{j,k}\right|
&=2^j\left|\int_{\mathbb R} (x(t)-x_N(t))\psi(2^jt-k)\,dt\right|\\
&\le \|\psi\|_{L^1}\|x-x_N\|_\infty \xrightarrow[N\to\infty]{}0,
\end{align*}
where $x-x_N$ is extended by zero outside $[0,1]$.
Consequently,
\begin{equation}\label{c_jk^m}
c_{j,k}=\sum_{m\ge0}c^{(m)}_{j,k}.
\end{equation}

For each fixed $j$, only finitely many $k$ satisfy
$S_{j,k}\cap[0,1]\neq\emptyset$. For every $N\ge0$, using the triangle inequality in
$\ell^p$ and Minkowski's inequality for the finite sum,
we obtain
\begin{align*}
A_j^{(p)} &:=\Big(\sum_k|c_{j,k}|^p\Big)^{1/p}
\leq\Big(\sum_k\Big|\sum_{0\le m\leq N}c^{(m)}_{j,k}\Big|^p\Big)^{1/p}+\Big(\sum_k\Big|\sum_{m>N}c^{(m)}_{j,k}\Big|^p\Big)^{1/p}\\
&\leq  \sum_{0\le m\leq N} \Big(\sum_k\Big|c^{(m)}_{j,k}\Big|^p\Big)^{1/p} + \Big(\sum_k\Big|2^j\int_\R(x-x_{N+1})(t)\psi_{j,k}(t)\,dt\Big|^p\Big)^{1/p}\\
&\le\sum_{m\ge0}A_{j,m}^{(p)}+(2^j+R+1)^{\frac1p}\|\psi\|_{L^1}\,\|x-x_{N+1}\|_\infty.
\end{align*}
Letting $N\to\infty$ and using $\|x-x_{N+1}\|_\infty\to0$ proves 
\begin{equation}\label{eq:A_j upperbound}
A_j^{(p)}\le\sum_{m\ge0}A_{j,m}^{(p)} .
\end{equation}

\medskip\noindent
\textit{Step 2: Control on each parent interval.}
Since $g_m=x_{m+1}-x_m$ is continuous, piecewise linear on the intervals of $\pi^{m+1}$, and vanishes at the
points of $\pi^m$, its maximum on each interval of $\pi^m$ is attained at some point of $\pi^{m+1}$.
Following the notation $I^m_{k'}=[t^m_{k'},t^m_{k'+1}]$, and using H\"older's inequality, we obtain
\begin{align}
\max_{t\in I^m_{k'}}|g_m(t)|
&\le 2\sum_{\{\ell\,:\,I^{m+1}_\ell\subset I^m_{k'}\}} \big|x (t^{m+1}_{\ell+1})-x(t^{m+1}_{\ell})\big|
\nonumber\\
&\le 2\lfloor cb\rfloor^{1-\frac1p} \Bigg( \sum_{\{\ell\,:\,I^{m+1}_\ell\subset I^m_{k'}\}} \big|x(t^{m+1}_{\ell+1})-x(t^{m+1}_{\ell})\big|^p
\Bigg)^{1/p}.
\label{eq:max-parent-reverse}
\end{align}
Here $b$ and $c$ are the constants from \eqref{eq.balance} and \eqref{def: complete refining}.


\medskip\noindent
\textit{Step 3: Estimating the coefficients at the two scales.}
Instead of bounding $c_{j,k}$ directly, we now bound $c^{(m)}_{j,k}$ from \eqref{c_jk^m} instead. Now similar to $J_1(n)$ as defined in Theorem \ref{thm: eta to wavelet}, we set $n=n(j):=\max\{m:|\pi^m|\ge2^{-j}\}$ as in Proposition \ref{prop:reverse-gen}.

\medskip

\underline{Case 1: $m>n$.}
Since $m>n$, $|\pi^m|\leq|\pi^{n+1}|<2^{-j}\leq|\pi^n|$. So we get,
\begin{align*}
|c_{j,k}^{(m)}|
&=\Big|2^j\int_\R (x_{m+1}(t)-x_m(t))\psi_{j,k}(t)\,dt\Big|\\
&\leq 2^j\|\psi\|_\infty
\int_{\supp\psi_{j,k}}|x_{m+1}(t)-x_m(t)|\,dt\\
&=2^j\|\psi\|_\infty
\sum_{\{k'\,:\,\supp\psi_{j,k}\cap
{I^m_{k'}}\neq\emptyset\}}
\int_{\supp\psi_{j,k}\cap {I^m_{k'}}}
|x_{m+1}(t)-x_m(t)|\,dt\\
&\overset{\text{Step 2}}{\lessapprox}
2^j\|\psi\|_\infty
\sum_{\{k'\,:\,\supp\psi_{j,k}\cap
{I^m_{k'}}\neq\emptyset\}}
|\pi^m|\left(2\lfloor cb\rfloor^{1-\frac1p}\Big(\sum_{\{\ell\,:\,I^{m+1}_\ell\subset{I^m_{k'}}\}}|x(t^{m+1}_{\ell+1})-x(t^{m+1}_{\ell})|^p\Big)^{1/p}\right).
\end{align*}
Now notice that from \eqref{eq:count1},
\[
{
\#\{k'\,:\,\supp\psi_{j,k}\cap I^m_{k'}\neq\emptyset\}\leq \frac{cR2^{-j}}{|\pi^m|}+2\lessapprox \frac{2^{-j}}{|\pi^m|}
},
\]
{where the last inequality follows from
$|\pi^m|<2^{-j}$.}
So combining and taking a sum over $k$ we get:
\begin{align*}
\sum_k|c_{j,k}^{(m)}|^p
&\lessapprox 2^{pj}\sum_k\Bigg(\sum_{\{k'\,:\,\supp\psi_{j,k}\cap{I^m_{k'}}\neq\emptyset\}}
|\pi^m|\Big(\sum_{\{\ell\,:\,I^{m+1}_\ell\subset{I^m_{k'}}\}}|x(t^{m+1}_{\ell+1})-x(t^{m+1}_{\ell})|^p\Big)^{1/p}\Bigg)^p\\
&\overset{\text{H\"older}}{\lessapprox}
2^{pj}\Big(\frac{2^{-j}}{|\pi^m|}\Big)^{p-1}\sum_k\sum_{\{k'\,:\,\supp\psi_{j,k}\cap
{I^m_{k'}}\neq\emptyset\}}|\pi^m|^p\Big(\sum_{\{\ell\,:\,I^{m+1}_\ell\subset
{I^m_{k'}}\}}|x(t^{m+1}_{\ell+1})-x(t^{m+1}_{\ell})|^p\Big)\\
&=2^j|\pi^m|\sum_k  \sum_{\{k'\,:\,\supp\psi_{j,k}\cap  {I^m_{k'}}\neq\emptyset\}}
\Big(\sum_{\{\ell\,:\,I^{m+1}_\ell\subset {I^m_{k'}}\}}
|x(t^{m+1}_{\ell+1})-x(t^{m+1}_{\ell})|^p\Big).
\end{align*}
{
Moreover, for every fixed parent interval $I^m_{k'}$,
\eqref{eq:count2} gives
\[
\#\{k\,:\,\supp\psi_{j,k}\cap I^m_{k'}\neq\emptyset\} \leq 2^j|\pi^m|+R+1 \leq R+2, 
\]
since $|\pi^m|<2^{-j}$. Therefore, exchanging the sums over $k$
and $k'$, we get}
\begin{align*}
\sum_k|c_{j,k}^{(m)}|^p
&\lessapprox 2^j|\pi^m| \sum_{k'} \Big( \sum_{\{\ell\,:\,I^{m+1}_\ell\subset {I^m_{k'}}\}}
|x(t^{m+1}_{\ell+1})-x(t^{m+1}_{\ell})|^p \Big)\\
&{= 2^j|\pi^m| \sum_{\ell} |x(t^{m+1}_{\ell+1})-x(t^{m+1}_{\ell})|^p}\\
&=2^j|\pi^m|[x]^{(p)}_{\pi^{m+1}}(1).
\end{align*}
Finally, note that in the above calculation the $\lessapprox$ involves a constant which is independent of {$m$ and $j$}. Additionally, since $\pi$ is complete refining, using the constant $a$ from \eqref{def: complete refining}, we have $|\pi^m|\leq(1+a)^{n-m}|\pi^n|$. So we get
\begin{align}\label{A^m--lower}
   \sum_{m>n} A_{j,m}^{(p)}  
&\lessapprox \sum_{m>n} (2^j (1+a)^{n-m}|\pi^n|)^\frac1p \left([x]^{(p)}_{\pi^{m+1}} (1)\right)^\frac1p \nonumber\\
&\lessapprox (2^j |\pi^n|)^\frac1p \sum_{m>n} \left((1+a)^{n-m}[x]^{(p)}_{\pi^{m+1}} (1)\right)^\frac1p \nonumber\\
&\lessapprox \sum_{m>n} (1+a)^{(n-m)\frac1p} \big( [x]^{(p)}_{\pi^{m+1}} (1)\big)^\frac1p
\end{align}
{where the last inequality follows from $2^j|\pi^n|<b$.}

\smallskip\noindent
\underline{Case 2: $m\le n$.} In this case, from the construction of $n=n(j)$, we have $2^{-j}\le|\pi^n|\le|\pi^m|\le b|\pi^{m+1}|$.
Using the vanishing moment of $\psi$, for any fixed $s\in S_{j,k}$ we have
\[
c^{(m)}_{j,k}=2^j\int_{\mathbb R}(g_m(t)-g_m(s))\psi(2^jt-k)\,dt.
\]
So $|c^{(m)}_{j,k}|\le\|\psi\|_{L^1}\operatorname{osc}_{S_{j,k}}(g_m)$. On each $I^{m+1}_\ell$, the function $g_m$ is linear with slope $|\Delta_{I_\ell^{m+1}} g_m|/|I^{m+1}_\ell|\le c\,|\Delta_{I_\ell^{m+1}} g_m|/|\pi^{m+1}|$ using the balanced property of the partition sequence, and $|S_{j,k}|=R2^{-j}$; hence, with $L_{j,k}:=\{\ell: I^{m+1}_\ell\cap S_{j,k}\neq\emptyset\}$, for any $s<t$ in $S_{j,k}$ we have
\[
|g_m(t)-g_m(s)|\le \sum_{\ell\in L_{j,k}}
\frac{|\Delta_{I_\ell^{m+1}}g_m|}{|I_\ell^{m+1}|}
\,|[s,t]\cap I_\ell^{m+1}|
\leq \frac{cR\,2^{-j}}{|\pi^{m+1}|}
\sum_{\ell\in L_{j,k}}|\Delta_{I^{m+1}_\ell}g_m|.
\]
Taking the supremum over $s,t\in S_{j,k}$ gives the same bound for $\operatorname{osc}_{S_{j,k}}(g_m)$. Moreover, by \eqref{eq:count1},
\[
\#L_{j,k}\le\frac{cR\,2^{-j}}{|\pi^{m+1}|}+2\le cRb+2.
\]
By H\"older's inequality, it follows that 
\[
\begin{aligned}
|c^{(m)}_{j,k}|^p
&\le C\Big(\frac{2^{-j}}{|\pi^{m+1}|}\Big)^p
\Big(\sum_{\ell\in L_{j,k}}|\Delta_{I^{m+1}_\ell}g_m|\Big)^p\\
&\overset{\text{H\"older}}{\le}
C\Big(\frac{2^{-j}}{|\pi^{m+1}|}\Big)^p
(\#L_{j,k})^{p-1}
\sum_{\ell\in L_{j,k}}|\Delta_{I^{m+1}_\ell}g_m|^p\\
&\le C'\Big(\frac{2^{-j}}{|\pi^{m+1}|}\Big)^p
\sum_{\ell\in L_{j,k}}|\Delta_{I^{m+1}_\ell}g_m|^p.
\end{aligned}
\]
By \eqref{eq:count2} and $2^j|\pi^{m+1}|\ge1/b$ since $m\le n$, a fixed $\ell$ belongs to $L_{j,k}$ for at most $2^j|\pi^{m+1}|+R+1\le (R+2)b\,2^j|\pi^{m+1}|$ values of $k$.

{
Now, for each child $I^{m+1}_\ell\subset I^m_{k'(\ell)}$, since $x_m$ is affine on $I^m_{k'(\ell)}$ and $x_{m+1}$ coincides with $x$ at the endpoints of $I^{m+1}_\ell$, we have
\[
|\Delta_{I^{m+1}_\ell}g_m|
\le |\Delta_{I^{m+1}_\ell}x|+|\Delta_{I^m_{k'(\ell)}}x|.
\]
Since each parent contains at most $\lfloor cb\rfloor$ children, H\"older's inequality gives
\[
\sum_\ell|\Delta_{I^m_{k'(\ell)}}x|^p
\le \lfloor cb\rfloor^p[x]^{(p)}_{\pi^{m+1}}(1),
\]
and therefore
\[
\sum_\ell|\Delta_{I^{m+1}_\ell}g_m|^p
\le C[x]^{(p)}_{\pi^{m+1}}(1).
\]
Summing over $k$ and using the previous counting estimate, we get
\[
\begin{aligned}
\sum_k|c^{(m)}_{j,k}|^p
&\le C\Big(\frac{2^{-j}}{|\pi^{m+1}|}\Big)^p
2^j|\pi^{m+1}|
\sum_\ell|\Delta_{I^{m+1}_\ell}g_m|^p\\
&= C\Big(\frac{2^{-j}}{|\pi^{m+1}|}\Big)^{p-1}
\sum_\ell|\Delta_{I^{m+1}_\ell}g_m|^p\\
&\le C'\big(2^j|\pi^m|\big)^{1-p}
[x]^{(p)}_{\pi^{m+1}}(1),
\end{aligned}
\]
where the last inequality also uses $|\pi^{m+1}|\ge|\pi^m|/b$.
}

Since $\pi$ is complete refining, using the constant from \eqref{def: complete refining} we have, for $m\le n$, the lower bound $|\pi^m|\ge(1+a)^{n-m}|\pi^n|$. As $1-p<0$ we get
\begin{align}
\sum_{m\leq n} A_{j,m}^{(p)}
&= \sum_{m\leq n} \big(\sum_k|c^{(m)}_{j,k}|^p\big)^{1/p}
\lessapprox \sum_{m\leq n} \big(\big(2^j|\pi^m|\big)^{1-p}[x]^{(p)}_{\pi^{m+1}}(1)\big)^{1/p} \nonumber\\
&\leq \sum_{m\leq n} \big(\big(2^j (1+a)^{(n-m)}|\pi^n| \big)^{1-p}[x]^{(p)}_{\pi^{m+1}}(1)\big)^{1/p} \nonumber\\
&= (2^j |\pi^n|)^{\frac1p-1}\sum_{m\leq n}  (1+a)^{-(n-m)(1-\frac1p)}  \big([x]^{(p)}_{\pi^{m+1}}(1)\big)^{1/p} \nonumber\\
&\leq \sum_{m\leq n} (1+a)^{-(n-m)(1-\frac1p)} \big( [x]^{(p)}_{\pi^{m+1}}(1)\big)^{1/p}
\label{A^m--upper}
\end{align}
{where the last inequality follows from $2^j|\pi^n|\ge1$ and $\frac1p-1<0$.}

Finally combining \eqref{eq:A_j upperbound}, \eqref{A^m--lower}
and \eqref{A^m--upper} we get,
\begin{align*}
A_j^{(p)}=\Big(\sum_k|c_{j,k}|^p\Big)^{1/p}\le\sum_{m\le n}A_{j,m}^{(p)}+\sum_{m>n}A_{j,m}^{(p)}
\lessapprox \sum_{m\ge 0} \rho^{\,|m-n(j)|}\Big( [x]^{(p)}_{\pi^{m+1}}(1)\Big)^{1/p},
\end{align*}
where $\rho$ is defined in \eqref{eq:rho}. This completes the proof of \eqref{eq:main- converse 1}.

\medskip\noindent
\textit{Step 4: The asymptotic estimate.}
Let $L:=\limsup_{m\to\infty}\big([x]_{\pi^{m+1}}^{(p)}(1)\big)^{1/p}$.
If $L=\infty$, \eqref{eq:main-converse 2} is immediate. Otherwise, fix $\varepsilon>0$. By definition of the limsup, there exists $M_0$ such that $\big([x]_{\pi^{m+1}}^{(p)}(1)\big)^{1/p}\le L+\varepsilon$ for every $m\ge M_0$.
From \eqref{eq:main- converse 1}, we have
\[
A_j^{(p)}
\le C_1\sum_{m<M_0}\rho^{|m-n(j)|}\big([x]_{\pi^{m+1}}^{(p)}(1)\big)^{1/p}
+C_1\sum_{m\ge M_0}\rho^{|m-n(j)|}\big([x]_{\pi^{m+1}}^{(p)}(1)\big)^{1/p}.
\]
First, since $n(j)\to\infty$ as $j\to\infty$, for every fixed $m$ we have $\rho^{|m-n(j)|}\to0$. As the first sum contains only finitely many terms, we get
\[
\lim_{j\to\infty}\sum_{m<M_0}\rho^{|m-n(j)|}\big([x]_{\pi^{m+1}}^{(p)}(1)\big)^{1/p}=0.
\]
For the second sum, using $\big([x]_{\pi^{m+1}}^{(p)}(1)\big)^{1/p}\le L+\varepsilon$ for $m\ge M_0$, we obtain
\[
\sum_{m\ge M_0}\rho^{|m-n(j)|}\big([x]_{\pi^{m+1}}^{(p)}(1)\big)^{1/p}
\le (L+\varepsilon)\sum_{m\ge0}\rho^{|m-n(j)|}.
\]
Moreover,
\[
\sum_{m\ge0}\rho^{|m-n(j)|}
\le 1+2\sum_{r\ge1}\rho^r
=\frac{1+\rho}{1-\rho}<\frac2{1-\rho}.
\]
Combining these estimates and taking the limsup as $j\to\infty$, we get
\[
\limsup_{j\to\infty}A_j^{(p)}
\le \frac{2C_1}{1-\rho}(L+\varepsilon).
\]
Letting $\varepsilon\downarrow0$ and raising to the power $p$
proves \eqref{eq:main-converse 2}.
\end{proof}

\subsection{Proof of Proposition \ref{prop: invariance across partition}}

\begin{proof}[Proof of Proposition \ref{prop: invariance across partition}] 
In the proof of Theorem \ref{thm: eta to wavelet} up to \eqref{Eq:pvar bound by A_j} we have never used the relationship between $j,n$. So for $j$-th wavelet level of $x$, denoted by $X_j$ we get
\begin{align*}
\sum_{\ell=0}^{N(\pi^n)-1}\left|X_j(t_{\ell+1}^n)-X_j(t_\ell^n)\right|^p
&\leq {C_{p,\psi,R,c}} \min\left\{(2^j|\pi^n|)^{p-1},1\right\} \left(A^{(p)}_j\right)^p,\end{align*}
for all $n,j$.
{Now, likewise to the proof of Theorem~\ref{thm: eta to wavelet}, apply Minkowski's inequality to
\[
x^m:=\tilde x+g+\sum_{j\le m}X_j.
\]
Since $\sum_j A_j^{(p)}<\infty$, the wavelet series converges uniformly and
\[
\|x-x^m\|_\infty
\le(R+1)\|\psi\|_\infty\sum_{j>m}A_j^{(p)}\longrightarrow0.
\]
The affine and low-frequency terms satisfy
$([\tilde x+g]_{\pi^n}^{(p)}(1))^{1/p}\le C_0|\pi^n|^{1-1/p}$.
Hence, passing to the limit as $m\to\infty$, we obtain
\[
\big([x]^{(p)}_{\pi^n}(1)\big)^{1/p}
\le C_0|\pi^n|^{1-1/p}
 + C\sum_{j\ge0}\min\big\{(2^j|\pi^n|)^{1-\frac1p},1\big\}A^{(p)}_j.
\]
}
{The additional term $C_0|\pi^n|^{1-1/p}$ tends to zero as $n\to\infty$.} Now, under the assumption of $\sum_{j\geq 0} A^{(p)}_j < \infty$, which is independent of the sequence of partitions $\pi$, given any $\epsilon>0$ there exists $N_0$ such that ${\sum_{j>N_0} A^{(p)}_j < \epsilon}$. So 
\begin{align*}
\limsup_n\big([x]^{(p)}_{\pi^n}(1)\big)^{1/p}&\leq \limsup_n C\sum_{j\ge0}\min\big\{(2^j|\pi^n|)^{1-\frac1p},1\big\}A^{(p)}_j \\
& \leq C \limsup_n \sum_{j\leq N_0}\min\big\{(2^j|\pi^n|)^{1-\frac1p},1\big\}A^{(p)}_j + {C}\limsup_n \sum_{j>N_0} A^{(p)}_{j} \\
&\leq C  \sum_{j\leq N_0} (\limsup_n \min\big\{(2^j|\pi^n|)^{1-\frac1p},1\big\})A^{(p)}_j {+ C\epsilon \leq C\epsilon}.
\end{align*}
Since the above argument is true for all $\epsilon>0$ and for any balanced sequence of partitions with vanishing mesh $\pi$, we get 

\begin{align}\label{Eq:1}\sum_{j\geq 0} A^{(p)}_j < \infty \quad \implies \quad x\in V^p_\pi\subset \mathcal X^p_\pi \text{ and } [x]^{(p)}_{\pi} \equiv 0 \; \text{ for all balanced } \pi. \end{align}

\par For (ii) let $\pi$ be balanced and complete refining, $p> 1$, and $x\in\mathcal X^p_\pi\cap C^\alpha([0,1])$ for some $\alpha>0$. 
Fix $0<\alpha_0<\min\{\alpha,1\}$. For all $r>p$ we first use H\"older inequality and then use the bound \eqref{eq: bound c_jk} to get,
\[
\big(A^{(r)}_j\big)^r\le\Big(\sup_k|c_{j,k}|\Big)^{r-p}\big(A^{(p)}_j\big)^p
\lessapprox \Big(\sup_{i\ge0}A^{(p)}_i\Big)^{p}\,2^{-\alpha_0(r-p)j}.
\]
By Proposition~\ref{prop:reverse-gen}, $\sup_jA^{(p)}_j<\infty$, so $A^{(r)}_j\le C\,2^{-\alpha_0(1-\frac pr)j}$ and $\sum_{j\ge0}A^{(r)}_j<\infty$.

Combining with \eqref{Eq:1} the proof is complete. 
\end{proof}

\bibliographystyle{abbrv}
\bibliography{ref}
\end{document}